\documentclass{birkjour}
 \newtheorem{thm}{Theorem}[section]
 \newtheorem{cor}[thm]{Corollary}
 \newtheorem{lem}[thm]{Lemma}
 
 \theoremstyle{definition}
 
 \theoremstyle{remark}

 \numberwithin{equation}{section}

\begin{document}

%
%
%
%
%
%
%
%
%

\title[An Example for birkjour]
 {The Singular Moser-Trudinger Inequality in the Unit Ball of $\mathbb{R}^N$}

\author[Qi Xia]{Qi Xia\textsuperscript{1,2,*}}

\address{%
\textsuperscript{1} School of Mathematical Sciences,
Dalian University of Technology, Dalian, 116024, China\\
\textsuperscript{2} DUT-BSU Joint Institute,
Dalian University of Technology, Dalian, 116024, China}

\email{xq19991231@mail.dlut.edu.cn}

\noindent \textbf{Corresponding author:} Qi Xia

\author[Yufeng Lu]{Yufeng Lu\textsuperscript{1}}

\address{\textsuperscript{1} School of Mathematical Sciences, Dalian University of Technology, Dalian, 116024, China}

\email{luf@dlut.edu.cn}



\date{May 181, 2026}

\begin{abstract}
In this paper, we employ the concentration-compactness principle
to show that if the standard
Sobolev norm $\left\| \cdot \right\|_{ W^{1,N, \tau} }^N : = \int_{ \mathbb{B} } \left| \nabla \cdot \right|^N + \tau \left| \cdot \right|^N dx $, then the supremum of
\begin{flalign*}
	\underset{u \in W_0^{1,N} \left( \mathbb{B} \right) \setminus \{0\}, \left\| u \right\|_{W^{1,N, \tau} } \leq 1 }{\sup} \int_{\mathbb{B}} \frac{1}{|x|^{\beta}} \Psi \cdot \mu_{\beta,0} \left(u \right) dx,
\end{flalign*}
where $\Psi (t) = e^t - \sum_{j=0}^{N-1} \frac{t^j}{j!}$ and $\mu_{\beta,0} \left(u \right) = \alpha_N \left( 1 - \frac{\beta}{N }\right) u^{ \frac{N}{N-1} } $, over all such functions is uniformly bounded. Furthermore, we also prove
the existence of extremals.
\end{abstract}

\maketitle

\section{Introduction} 

Let $\mathbb{B} := \mathbb{B}_1$ be the unit ball of $\mathbb{R}^N$, $N \geq 2$, and let $\omega_{N-1}$ denote the surface of $\mathbb{B}$. Moreover, let $W_0^{1,N} \left( \mathbb{B} \right)$  be the completion of $C_0^{\infty} \left( \mathbb{B} \right)$ in $W^{1,N} \left( \mathbb{B} \right)$, equipped with the equivalent Dirichlet norm $\left\| \nabla \cdot \right\|_{L^N} := \left( \int_{ \mathbb{B} } | \nabla \cdot |^N dx \right)^{ \frac{1}{N} }$. Then it is well known that
\begin{flalign*}
	 & W_0^{1,N} \left( \mathbb{B} \right) \not\hookrightarrow L^{\infty} \left( \mathbb{B} \right),\\
	 & W_0^{1,N} \left( \mathbb{B} \right) \hookrightarrow L^p \left( \mathbb{B} \right),~ \forall p \in [1, + \infty).
\end{flalign*}
In \cite{17} and \cite{18}, Trudinger and Moser proved that there exists $\alpha > 0$ such that $W_0^{1,N} \left( \mathbb{B} \right)$ is embedded
into the Orlicz space $L_{\phi_{\alpha}} \left( \mathbb{B} \right)$ generated by the Young function $\phi_{\alpha} \left( t \right) = e^{ \alpha |t|^{ \frac{N}{N-1} } } - 1$, and there exist a sharp constant $\alpha_N = N \omega_{N-1}^{ \frac{1}{N-1} }$ and positive constants $C$ such that 
\begin{flalign*}
	\underset{u \in W_0^{1,N} \left( \mathbb{B} \right) \setminus \{0\}, \left\| \nabla u \right\|_{L^N } = 1 }{\sup} \int_{\mathbb{B}} e^{ \alpha |u|^{ \frac{N}{N-1} } } dx \leq C |\mathbb{B} |, ~ \forall \alpha \leq \alpha_N.
\end{flalign*}
On the other hand, for the exponential $e^{\alpha u^{ \frac{N}{N-1} } }$ with $\alpha > \alpha_N$, the supremum above is $+\infty$. The Moser-Trudinger inequality has been used in the theory of elliptic partial differential equation and in geometric analysis; see, e.g., \cite{1,2,3,4,5,6,7,8,10}.

The Moser-Trudinger inequality was generalized by Adimurthi and Sandeep in   \cite{20} to the singular case. More precisely, they proved that, for every $\alpha >0$ and $\beta \in [0,N)$, satisfying $ \frac{\alpha}{\alpha_N} + \frac{\beta}{N} \leq 1 $, where $\alpha_N = N \omega_{N-1}^{ \frac{1}{N-1} }$, there holds
\begin{flalign*}
	\underset{u \in W_0^{1,N} \left( \Omega \right), \left\| \nabla u \right\|_{L^N}^N \leq 1 }{\sup } \int_{\Omega} \frac{ e^{ \alpha u^{ \frac{N}{N-1} } } -1 }{ |x|^{\beta} } dx < \infty.
\end{flalign*}
It was also proved in \cite{21} in the two-dimensional case. In \cite{22},it was  proved that the supremum is attained. These results were extended to higher dimensions in \cite{23}. 

The Moser-Trudinger inequality was extended to the entire space $\mathbb{R}^N$ by Adachi and Tanaka in \cite{26} in the subcritical growth case. Moreover, increasing attention has been paid to the critical growth case. Consider
\begin{flalign*}
	\Phi \left( t \right) = e^t - \sum_{j=1}^{N-2} \frac{t^j}{j !},
\end{flalign*}
which was first considered by Cao in $\mathbb{R}^2$ in \cite{10} and by do \'{O} in arbitrary dimensions in \cite{11}. Moreover, Li and Ruf proved the following result in \cite{12},
\begin{flalign*}
	\underset{u \in W_0^{1,N} \left( \Omega \right), \left\| u\right\|_{ W^{1,N} } \leq 1}{\sup} \int_{\Omega} \Phi \left( \alpha |u|^{ \frac{N}{N-1} } \right) dx < \infty,~ \alpha\leq \alpha_N,
\end{flalign*}
In addition, $\alpha_N$ is the sharp constant; that is, the above supremum is $+\infty$ for every $\alpha > \alpha_N$. Nguyen also considered the compactness of maximizing sequences and the existence of extremal functions for this type of inequality in \cite{16}. Using rearrangement arguments and Young's inequality, Adimurthi and Yang extended this type of Moser-Trudinger inequality in the presence of singular potentials in \cite{13} and studied the compactness of extremal functions in \cite{15}. More precisely, they proved that
\begin{flalign*}
	\underset{u \in W^{1,N} \left( \mathbb{R}^N \right) \setminus \{0\}, \int_{\mathbb{R}^N} |\nabla u|^N + \tau |u|^N dx \leq1 }{\sup} \int_{ \mathbb{R}^N } \frac{ \Phi \left( \alpha_N \left( 1- \beta \right) |u|^{ \frac{N}{N-1} }  \right) }{ |x|^{ N \beta } }  dx < \infty,
\end{flalign*}
for every $0 \leq \beta <1$ and $\tau >0$. Yang also proved the existence of extremal functions by using blow-up analysis in \cite{14}. In addition, de Souza used blow-up analysis and cut-off functions to prove the existence of extremal functions in \cite{25} as follows,
\begin{flalign*}
	\int_{\mathbb{R}^N} \left\lbrace \Phi \left( \alpha_N \left( 1 + \alpha \left\| u \right\|_{L^N}^N \right)^{ \frac{1}{N-1} } u^{ \frac{N}{N-1} } \right) - \frac{ \alpha_N^{N-1} \left( 1 + \alpha \left\| u \right\|_{L^N}^N \right) }{ \left( N-1 \right)! } u^N \right\rbrace dx,
\end{flalign*}
 Moreover, Nguyen considered the Moser-Trudinger-type inequality in \cite{24} as follows,
\begin{flalign*}
	\int_{ \mathbb{R}^N } \frac{1}{|x|^{\beta}} \left\lbrace \Phi \left( \alpha_N \left( 1- \frac{\beta}{N} \right) u^{ \frac{N}{N-1} } \right) - \lambda u^N \right\rbrace  dx,
\end{flalign*}  
where $\lambda < \frac{ \alpha_N^{N-1} \left( 1- \frac{\beta}{N} \right)^{N-1} }{ \left(N-1 \right)! }$. If not, then the concentration phenomena of subsequences cannot be avoided. In this paper, our first main work concerns the existence of extremal functions in the unit ball or a larger ball as follows, 
\begin{flalign*}
	\underset{u \in W_0^{1,N} \left( \mathbb{B} \right) \setminus \{0\}, \left\|u \right\|_{ W^{1,N, \tau} } \leq 1 }{\sup} \int_{\mathbb{B}} \frac{1}{|x|^{\beta}} \Psi \left( \alpha_N \left( 1 - \frac{\beta}{N} \right) u^{ \frac{N}{N-1} } \right) dx,
\end{flalign*}
where $\Psi (t) = \Phi (t) - \frac{t^{N-1}}{\left(N-1 \right)!}$, $\left\| \cdot \right\|_{ W^{1,N, \tau} }^N = \int_{\mathbb{B}} \left| \nabla \cdot \right|^N + \tau \left| \cdot \right|^N dx$.
More precisely, we prove that

\begin{thm}[Theorem 1.1]
	There exist constants $C>0$, s.t.,  
	\begin{flalign} \label{eq: 1.1}
		\underset{u \in W_0^{1,N} \left( \mathbb{B} \right) \setminus \{0\}, \left\| u\right\|_{W^{1,N, \tau} } \leq 1 }{\sup} \int_{\mathbb{B} } |x|^{- \beta} \Psi \left( \alpha_N \left(1 - \frac{\beta}{N}  \right) |u|^{ \frac{N}{N-1} } \right)dx \leq C.
	\end{flalign} 
	For any $\alpha $ and any $u \in W^{1,N} \left( \mathbb{B} \right)$, there holds 
	\begin{flalign*}
		\int_{\mathbb{B} } |x|^{- \beta} \Psi \left( \alpha \left(1 -\frac{\beta}{N} \right) |u|^{ \frac{N}{N-1} } \right) dx < \infty. 
	\end{flalign*}
	While, The inequality is sharp, where $\alpha_N = N \omega_{N-1}^{\frac{1}{N-1}}$, and $\Psi(t) = e^t - \sum_{n=0}^{N-1} \frac{t^n}{n !}$. Also, the supremum of \eqref{eq: 1.1} can be attained by some functions. 
\end{thm}

Another crucial question is the compactness of the embedding $W_0^{1,N} \left( \Omega \right) \hookrightarrow L_{ \phi_{\alpha} } \left( \Omega \right)$. Lions proved that the embedding $W_0^{1,N} \left( \mathbb{B} \right) \hookrightarrow L_{\phi_{\alpha}} \left( \mathbb{B} \right)$ is compact when positive constant $p$ is sufficiently small on bounded domains $\Omega$ in \cite{19}, 
\begin{thm}
	Let $\{ u_k \}_k$ be a sequence of functions in $W_0^{1,N} \left(\Omega \right)$ with $\left\| \nabla u_k \right\|_{L^N} =1$ such that $u_k \rightharpoonup u_0 \neq 0$ in $W_0^{1,N} \left( \Omega \right)$. Then we have 
	\begin{flalign*}
		\underset{k}{\sup} \int_{\Omega} e^{ \alpha_N p |u_k|^{ \frac{N}{N-1} } } dx < \infty,
	\end{flalign*}
	for any $0 < p < \frac{1}{ \left( 1- \left\| \nabla u_0 \right\|_{L^N}^N \right)^{ \frac{1}{N-1} } }$.
\end{thm}
According to the principle due to Lions, de Souza also established the following improvement of the Trudinger–Moser inequality in \cite{9},
\begin{thm}
	Let $\{u_k\}_k$ be a sequence in $W^{1,N} \left( \mathbb{R}^N\right)$ such that $\left\| u_k \right\|=1$ and $u_k \rightharpoonup u_0 \neq 0$ in $W^{1,N} \left( \mathbb{R}^N\right)$. If
	\begin{flalign*}
		0 < p < p_N \left( u_0 \right) : = \frac{1}{\left( 1 - \left\| u_0 \right\|^N \right)^{\frac{1}{N-1}  }  },
	\end{flalign*}
	then
	\begin{flalign*}
		\underset{k}{\sup} \int_{ \mathbb{R}^N } \Phi \left( \alpha_N p u_k \right) dx < \infty.
	\end{flalign*}
	Moreover, $ p_N \left( u_0 \right)$ is  sharp.
\end{thm} 
In our second main result, we extend the concentration-compactness principle to singular versions.

The remaining part of this paper is organized as follows: In Section 2, we display several
key estimates to prove the concenrtration-compactness principle. While, Theorem 1.1 is proved in Section 3.

In order to prove the second part of Theorem 1.1. We prove that, for any fixed constant $\alpha > \alpha_N \left(1 - \frac{\beta}{N} \right)$, there exists sequences $\{ u_{n} \}_{n} \subset W_0^{1,N} \left( \mathbb{B} \right) \setminus \{0\}$, $\left\| \nabla u_{n} \right\|_{ W^{1,N,\tau} } \leq 1$ s.t. 
\begin{flalign*}
	\underset{n \rightarrow \infty}{\lim} \int_{ \mathbb{B} } |x|^{- \beta} \Psi \left( \alpha |u_n|^{ \frac{N}{N-1} } \right) dx = + \infty.
\end{flalign*}
From Lions' Lemma, we get $u_n \rightharpoonup 0$. Then by the compact embedding theorem, we may assume that $\left\|u_n \right\|_{L^p} \rightarrow 0$ for any $p>1$, then $\left\| u_n \right\|_{ W^{1,N, \tau} } \rightarrow 1$, and 
\begin{flalign*}
	\alpha \left( \frac{u_n}{ \left\| u_n \right\|_{ W^{1,N, \tau} } } \right)^{ \frac{N}{N-1} } > \beta_0 u_n^{ \frac{N}{N-1} },
\end{flalign*} 
where $\beta_0 \in \left(\alpha_N \left( 1 - \frac{\beta}{N} \right), \alpha \right)$. Moreover,
\begin{flalign*}
	\underset{n \rightarrow \infty}{\lim} \int_{\mathbb{B}} |x|^{ - \beta } \Psi \left( \alpha \left( \frac{ \left|u_n \right| }{ \left\| u_n \right\|_{ W^{1,N, \tau} } } \right)^{ \frac{N}{N-1} }  \right) dx & \geq \underset{n \rightarrow \infty}{\lim} \int_{\mathbb{B}} |x|^{- \beta} \Psi \left( \beta_0 \left|u_n \right|^{ \frac{N}{N-1} }  \right) dx\\
	& \geq 	\underset{n \rightarrow \infty}{\lim} \int_{\mathbb{B}} |x|^{ - \beta } \left( e^{ \beta_0 \left|u_n \right|^{ \frac{N}{N-1} } } - 1 \right) dx\\
	& = + \infty. 
\end{flalign*}
The first part of the Theorem 1.1 will be proved by blow-up analysis. 

From defination of $\Psi$, we have that
\begin{flalign*}
	- \operatorname{div} \left( |\nabla u|^{N-2} \nabla u \right) + \tau u^{N-1} = \frac{1}{\lambda^{\psi}} |x|^{ - \beta} |u|^{ \frac{1}{N-1} } \Psi^{\prime} \left( \beta_0 |u|^{ \frac{N}{N-1} }\right),
\end{flalign*}
where 
\begin{flalign*}
	\lambda^{\psi}_{\epsilon} = \int_{\mathbb{B}} |x|^{- \beta} |u|^{ \frac{N}{N-1} } \Psi^{\prime} \left( \beta_0 |u|^{ \frac{N}{N-1} } \right) dx.
\end{flalign*}
While, from the maximum principle and elliptic theory, we have that the functions $u$ mentioned above are $u>0$ in $\mathbb{B}$ and $u=0$ on $\partial \mathbb{B}$.

\section{Some Lemmas and other Theorems}

\begin{thm}
	For all $\alpha >0$ and $0 \leq \beta <N$, and $u \in W^{1,N} \left( \mathbb{R}^N\right)$, there holds 
	\begin{flalign} \label{eq: 2.1}
		\int_{\mathbb{R}^N} \frac{1}{|x|^{\beta} } \Psi \left( \alpha |u|^{ \frac{N}{N-1} } \right)  dx < \infty,
	\end{flalign}
    furthermore, we have for all $\alpha \leq \left( 1 - \frac{\beta}{N} \right) \alpha_N$ and $\tau >0$,
    \begin{flalign} \label{eq: 2.2}
    	\underset{ u \in W^{1,N} \left( \mathbb{R}^N\right) \setminus\{0\}, \left\| u \right\|_{W^{1,N, \tau}} \leq 1 }{\sup} \int_{\mathbb{R}^N} \frac{1}{|x|^{\beta} } \Psi \left( \alpha |u|^{ \frac{N}{N-1} } \right) dx < \infty,
    \end{flalign} 
    where 
    \begin{flalign*}
    	\left\| \cdot \right\|_{W^{1,N, \tau} }^N := \int_{\mathbb{R}^N } \left( |\nabla \cdot |^N + \tau |\cdot |^N \right) dx.  
    \end{flalign*}
    The inequality is sharp: for any $\alpha > \left( 1 - \frac{\beta}{N} \right) \alpha_N$, the supremum is inﬁnity.
\end{thm}

\begin{cor}
	For all $\alpha >0$ and $0 \leq \beta <N$, and $u \in W^{1,N} \left( \mathbb{B} \right)$, there holds 
	\begin{flalign*}
		\int_{\mathbb{R}^N} \frac{1}{|x|^{\beta} } \Psi \left( \alpha |u|^{ \frac{N}{N-1} } \right) dx < \infty,
	\end{flalign*}
	furthermore, we have for all $\alpha \leq \left( 1 - \frac{\beta}{N} \right) \alpha_N$ and $\tau >0$,
	\begin{flalign*}
		\underset{ u \in W_0^{1,N} \left( \mathbb{B}\right) \setminus\{0\}, \left\| u \right\|_{W^{1,N, \tau} } \leq 1 }{\sup} \int_{\mathbb{R}^N} \frac{1}{|x|^{\beta} } \Psi \left( \alpha |u|^{ \frac{N}{N-1} } \right)  dx < \infty,
	\end{flalign*} 
	where 
	\begin{flalign*}
		\left\| \cdot \right\|_{W^{1,N, \tau} }^N := \int_{\mathbb{B} } \left( |\nabla \cdot |^N + \tau |\cdot |^N \right) dx.  
	\end{flalign*}
	The inequality is sharp: for any $\alpha > \left( 1 - \frac{\beta}{N} \right) \alpha_N$, the supremum is inﬁnity.
\end{cor}

\begin{proof}
	From $\Psi (t) \leq \Phi (t)$, we have \ref{eq: 2.1} and \ref{eq: 2.2} are obvious, and we only show that the constant is sharp; i.e., for any $\alpha > \left( 1 - \frac{\beta}{N} \right) \alpha_N$, the supremum is inﬁnity.
	Let 
	\begin{flalign*}
		v_n \left(x, r \right) & = \frac{1}{\omega_{N-1}^{ \frac{1}{N} } }\\
		&\begin{cases}
			& \left( \ln n \right)^{ \frac{N-1}{N} }, ~ |x| \leq \frac{r}{n}, \\
			& \left( \ln n \right)^{ - \frac{1}{N} } \ln \left( \frac{r}{|x|} \right), ~ \frac{r}{n} \leq |x| \leq r,\\
			& 0, ~ |x| \geq r.
		\end{cases}
	\end{flalign*}
    We also denote that $\tilde{v}_n = \frac{v_n}{ \left\| v_n \right\|_{W^{1,N, \tau} } }$, then
    \begin{flalign*}
    	\int_{\mathbb{R}^N} \frac{1}{|x|^{\beta} } \Psi \left( \alpha |\tilde{v}_n|^{ \frac{N}{N-1} } \right) dx & \geq \int_{|x| \leq \frac{r}{n} } \frac{1}{|x|^{\beta} } \Psi \left( \alpha |\tilde{v}_n|^{ \frac{N}{N-1} } \right) dx\\
    	& \geq \Psi \left( \alpha |\tilde{v}_n|^{ \frac{N}{N-1} } \right) \frac{\omega_{N-1} }{N} \left( \frac{r}{n} \right)^{N- \beta}.
    \end{flalign*}
    From then on 
    \begin{flalign*}
    	\int_{|x| \leq \frac{r}{n}}\frac{1}{|x|^{\beta} } e^{ \alpha |\tilde{v}_n|^{ \frac{N}{N-1} } } dx \geq \frac{1}{4}
    	\frac{\omega_{N-1}}{N- \beta} \left( \frac{r}{n} \right)^{ N- \beta } n^{\alpha \omega_{N-1}^{- \frac{1}{N-1}  } 2^{ \frac{1}{N-1} } \left( 1 + O \left( \frac{1}{\ln n} \right) \right) }.
    \end{flalign*}
    Then
    \begin{flalign*}
    	& \Psi \left( \alpha |\tilde{v}_n|^{ \frac{N}{N-1} } \right) \frac{\omega_{N-1}}{N} \left( \frac{r}{n} \right)^{ N- \beta } \\
    	&\geq \left( n^{ \alpha \omega_{N-1}^{ - \frac{1}{N-1} }  } e^{ O \left(1 \right) } + O \left( \left( \frac{1}{\ln n} \right)^{N-1} \right) \right) \frac{\omega_{N-1}}{N}
    	\left( \frac{r}{n} \right)^{N- \beta}.
    \end{flalign*}
    The last term in the above inequality tends to inﬁnity as $n \rightarrow \infty$, thanks to $\alpha > \alpha_N$.
\end{proof}

\begin{thm} \label{thm: 2.1}
	For any $0 \leq \beta < N$, there exists a maximizing sequence for 
	\begin{flalign*}
		\underset{u \in W_0^{1,N} \left( \mathbb{B} \right) \setminus \{0\}, \left\|u \right\|_{ W^{1,N, \tau}} \leq 1  }{\sup} \int_{\mathbb{B}} \frac{1}{|x|^{\beta} } \Psi \cdot \mu_{\beta, 0 } \left( u \right) dx.
	\end{flalign*}
    That is, there exists a sequence $\{ u_k \}_k \subset W_0^{1,N} \left( \mathbb{B} \right)$ with $\left\|u_k \right\|_{ W^{1,N, \tau} } =1$ and
    \begin{flalign*}
    	& \underset{k \rightarrow \infty}{\lim} \int_{\mathbb{B}} \frac{1}{|x|^{\beta} } \Psi \cdot \mu_{\beta, \delta_k} \left( u_k \right) dx = \underset{u \in W_0^{1,N} \left( \mathbb{B} \right) \setminus \{0\}, \left\|u \right\|_{ W^{1,N, \tau} } \leq 1  }{\sup} \int_{\mathbb{B}} \frac{1}{|x|^{\beta} } \Psi \cdot \mu_{\beta,0} \left(u \right) dx,
    \end{flalign*}
    where, 
    \begin{flalign*}
    	\delta_k \rightarrow 0^+, ~ k \rightarrow \infty.
    \end{flalign*}
    Moreover, we can choose $u_k$ radially symmetric and radially decreasing.
\end{thm}

\begin{thm}
	On the unit ball, the supremum as follows is finite. Moreover, there exists a positive function $u_0 \in C^{1, \theta} \left( \overline{\mathbb{B}} \right)$ with $\left\|u_k\right\|_{ W^{1,N, \tau} } =1$ and
	\begin{flalign*}
		&\int_{\mathbb{B} } \frac{1}{|x|^{\beta} } \Psi \cdot \mu_{\beta, \delta} \left(u_0 \right) dx = \underset{u \in W_0^{1,N} \left( \mathbb{B} \right) \setminus \{0\}, \left\|u \right\|_{ W^{1,N, \tau} } \leq 1  }{\sup} \int_{\mathbb{B} } \frac{1}{|x|^{\beta} } \Psi \cdot \mu_{\beta, \delta} \left(u \right) dx.
	\end{flalign*}
\end{thm}

\begin{proof}
	Let $\{u_j\}_j \subseteq W_0^{1,N} \left( \mathbb{B} \right)$ be a maximizing sequence for the inequality, that is, $\left\| u_j \right\|_{W^{1,N, \tau} } = 1$ and
	\begin{flalign*}
		&\underset{j \rightarrow \infty}{\lim} \int_{\mathbb{B}} \frac{1}{|x|^{\beta} } \Psi \cdot \mu_{\beta, \delta} \left( u_j \right) dx =  \underset{u \in W_0^{1,N} \left( \mathbb{B} \right) \setminus \{0\}, \left\|u \right\|_{ W^{1,N, \tau} } \leq 1  }{\sup} \int_{\mathbb{B} } \frac{1}{|x|^{\beta} } \Psi \cdot \mu_{\beta, \delta} \left(u \right) dx.
	\end{flalign*} 
    We can assume $u_j \geq 0$ and we have that
    \begin{flalign*}
    	& u_j \rightharpoonup u, ~ W_0^{1,N} \left( \mathbb{B} \right);\\
    	& u_j \rightarrow u, ~ a.e.  ~ x \in  \mathbb{B};\\
    	& u_j \rightarrow u, ~ L^N \left( \mathbb{B} \right). 
    \end{flalign*}
    It is obvious that
    $\left\| u \right\|_{W^{1,N, \tau} } =1$. If not, that is, $\left\| u \right\|_{ W^{1,N, \tau} } <1$. From $ 1+ t \leq \frac{1}{1-t}$ for any $0 \leq t <1$, we have
    \begin{flalign*}
    	& \int_{\mathbb{B}} \left| \frac{1}{|x|^{\beta} } \Psi \left( \left( \alpha_N \left( 1 - \frac{\beta}{N} \right)- \delta \right) |u|^{\frac{N}{N-1} } \right) \right|^q dx \\
    	& \leq \int_{\mathbb{B}} \frac{1}{|x|^{q \beta} } \Psi \left( q \left( \alpha_N \left( 1 - \frac{\beta}{N} \right)- \delta \right) |u|^{\frac{N}{N-1} } \right) dx\\
    	& < \infty,
    \end{flalign*}
    for some $q >0$, by concentration-compactness principle. It is obvious that
    \begin{flalign*}
    	q \left( \alpha_N \left( 1 - \frac{\beta}{N} \right)- \delta \right) < \alpha_N \left( 1 - \frac{\beta}{N} \right).
    \end{flalign*}
    Also, we consider that 
    \begin{flalign*}
    	& \left| \int_{\mathbb{B}} \frac{1}{|x|^{\beta} } \left\lbrace \Psi \cdot \mu_{\beta, \delta} \left(u_j \right) - \Psi \cdot \mu_{\beta, \delta} \left( u \right) \right\rbrace dx \right|\\ & \leq I_1 + I_2 + I_3,
    \end{flalign*}
    where
    \begin{flalign*}
    	& I_1  = \int_{\mathbb{B} \cap \{ u_j \geq M \} } \frac{1}{|x|^{\beta} } \Psi \cdot \mu_{\beta, \delta} \left(u_j \right) dx, \\
    	& I_2 = \int_{\mathbb{B} \cap \{ u_j \leq M \}} \frac{1}{|x|^{\beta} } \Psi \cdot \mu_{\beta, \delta} \left(u_j \right) dx - \int_{\mathbb{B} \cap \{ u \leq M \}} \frac{1}{|x|^{\beta} } \Psi \cdot \mu_{\beta, \delta} \left(u \right) dx,\\
    	& I_3 =  \int_{\mathbb{B} \cap \{ u \geq M \} } \frac{1}{|x|^{\beta} } \Psi \cdot \mu_{\beta, \delta} \left(u \right) dx.
    \end{flalign*}
    From H\"{o}lder inequality and some $p$ such that $p \beta >1$, and 
    \begin{flalign*}
    	I_1 & = \int_{ \mathbb{B} \cap \{u_j \geq M \} } \frac{1}{|x|^{\beta} } \frac{ u_j \Psi \cdot \mu_{\beta, \delta} \left(u_j \right) }{u_j} dx\\
    	& \leq \frac{C \left( p \right)}{M} < \epsilon.
    \end{flalign*}
    From the dominated convergence theorem,
    \begin{flalign*}
    	I_2 < \epsilon.
    \end{flalign*}
    With $\Psi \in L^1 \left( \mathbb{B} \right)$, we have that, there exists constants $M_1 >0$ large enough such that
    \begin{flalign*}
    	I_3 : = \int_{ \mathbb{B} \cap \{ u \geq M_1 \} } \frac{1}{|x|^{\beta} } \Psi \cdot \mu_{\beta, \delta} \left(u \right) dx \leq \epsilon,
    \end{flalign*}
    where $\left| \{x \in \mathbb{B}: ~ u \geq M_1 \} \right| \leq \delta$. Then, we have that the supremum can be attained. On the other hand, $\left\| u \right\|_{ W^{1,N, \tau} } <1$, which implies that
    \begin{flalign*}
    	& \int_{\mathbb{B}} \frac{1}{|x|^{\beta} } \Psi \cdot \mu_{\beta, \delta} \left( u \right) dx < \int_{\mathbb{B}} \frac{1}{|x|^{\beta} } \Psi  \cdot \mu_{\beta, \delta} \left( \frac{u}{ \left\| u \right\|_{ W^{1,N, \tau} } } \right) dx.
    \end{flalign*}
    This leads to a contradiction with the result, which completes the proof.
\end{proof}

\begin{proof}
	\textbf{Proof of Theorem \ref{thm: 2.1}} Let $\eta$ be a cut-off function such that
	\begin{flalign*}
		\eta = 
	    \begin{cases}
			& 1, ~ \mathbb{B};\\
		    & 0,~ \mathbb{R}^N \setminus \mathbb{B}_2.
		\end{cases}
	\end{flalign*}
    For any $\varphi \in W^{1,N, \tau} \left( \mathbb{R}^N \right)$ with $\left\| \varphi \right\|_{ W^{1,N, \tau} } =1$, we have
    \begin{flalign*}
    	\varsigma^N \left( L \right) := \int_{\mathbb{R}^N } \left| \nabla \left( \eta \left( \frac{x}{L} \right) \varphi \right) \right|^N + \left| \eta \left( \frac{x}{L} \right) \varphi \right|^N dx \rightarrow 1,  
    \end{flalign*}
    as $L \rightarrow 1^{-}$. Using an argument of density, it is sufficient to prove that the equation holds for all $\varphi \in C^{\infty}_0 \left( \mathbb{R}^N \right)$. Then for any fixed $L$ and $R_k \geq 2L$, there exists a nonnegative function $u_k \in \mathcal{S} \left( \mathbb{B}_{R_k} \right) \cap C^{1, \theta} \left( \mathbb{B}_{R_k} \right)$, which is also an extremal function for inequality with $\delta_k$ on $\mathbb{B}_{R_k}$, we get that
    \begin{flalign*}
    	\int_{\mathbb{B}_L } \frac{1}{|x|^{\beta} } \Psi \cdot \mu_{\beta, \delta_k} \left( \frac{\varphi }{ \varsigma \left(L \right)} \right) dx
    	& \leq \int_{\mathbb{B}_{2L} } \frac{1}{|x|^{\beta} } \Psi \cdot \mu_{\beta, \delta_k} \left( \eta \left( \frac{x}{L} \right) \frac{\varphi }{ \varsigma\left(L \right)} \right) dx\\
    	& \leq \int_{\mathbb{B}_{R_k} } \frac{1}{|x|^{\beta}} \Psi \cdot \mu_{\beta, \delta_k} \left( u_k \right) dx.
    \end{flalign*}
    By the Levi lemma, we have that 
    \begin{flalign*}
    	\int_{\mathbb{B}_{2L} } \frac{1}{|x|^{\beta} } \Psi \cdot \mu_{\beta, 0} \left( \eta \left( \frac{x}{L} \right) \frac{\varphi }{ \varsigma\left(L \right)} \right) dx  \leq \underset{k \rightarrow \infty}{\lim \inf} \int_{\mathbb{B} } \frac{1}{|x|^{\beta}} \Psi \cdot \mu_{\beta, \delta_k} \left( u_k \right) dx.
    \end{flalign*}
    Letting $L \rightarrow 1^{-}$, we have that
    \begin{flalign*}
    	\int_{\mathbb{B} } \frac{1}{|x|^{\beta} } \Psi \cdot \mu_{\beta, 0} \left( \varphi \right) dx \leq \underset{k \rightarrow \infty}{\lim \inf} \int_{\mathbb{B} } \frac{1}{|x|^{\beta}} \Psi \cdot \mu_{\beta, \delta_k} \left( u_k \right) dx.
    \end{flalign*}
    Then 
    \begin{flalign*}
    	& \underset{u \in W_0^{1,N} \left( \mathbb{B} \right) \setminus \{0\}, \left\|u \right\|_{ W^{1,N, \tau} } \leq 1  }{\sup} \int_{\mathbb{B}} \frac{1}{|x|^{\beta} } \Psi \cdot \mu_{\beta, 0} \left( u \right) dx \leq \underset{k \rightarrow + \infty}{\lim \inf} \int_{\mathbb{B} } \frac{1}{|x|^{\beta} } \Psi \cdot \mu_{\beta, \delta_k} \left( u_k \right) dx.
    \end{flalign*}
    On the other hand, another inequality is obvious. Let $u_k^{*}$ be the Schwarz symmetrization of $u_k$, then by a well-known theorem of Polya and 
    Szeg\"{o}, we have that
    \begin{flalign*}
    	\varsigma_k^N := \left\| u_k^{*} \right\|_{W^{1,N, \tau} \left( \mathbb{B}_{R_k} \right) } \leq \left\| u_k \right\|_{ W^{1,N, \tau} \left( \mathbb{B}_{R_k} \right) } = 1.
    \end{flalign*}
    \begin{flalign*}
    	\int_{\mathbb{B}_{R_k} } \frac{1}{|x|^{\beta}} \Psi \cdot \mu_{\beta, \delta_k} \left( u_k^{*} \right)dx =\int_{\mathbb{B}_{R_k} } \frac{1}{|x|^{\beta}} \Psi \cdot \mu_{\beta, \delta_k} \left( u_k \right) dx.
    \end{flalign*}
    Then we have that
    \begin{flalign*}
    	\int_{\mathbb{B}_{R_k} } \frac{1}{|x|^{\beta}} \Psi \cdot \mu_{\beta, \delta_k} \left( \frac{u_k}{\varsigma_k} \right) dx  \geq \int_{\mathbb{B}_{R_k} } \frac{1}{|x|^{\beta}} \Psi \cdot \mu_{\beta, \delta_k} \left( u_k \right)dx.
    \end{flalign*}
    Since $\varsigma_k^{-1} u^{*}_k \in \mathcal{S} \left( \mathbb{B}_{R_k} \right)$, we have
    \begin{flalign*}
    	\int_{\mathbb{B}_{R_k} } \frac{1}{|x|^{\beta}} \Psi \cdot \mu_{\beta, \delta_k} \left( \frac{u_k}{\varsigma_k} \right)dx  \leq \int_{\mathbb{B}_{R_k} } \frac{1}{|x|^{\beta}} \Psi \cdot \mu_{\beta, \delta_k} \left( u_k \right) dx.
    \end{flalign*}
    Then we have that the inequality is an equality, which implies that $\varsigma_k = 1$ and then, we can assume that $u_k$ is radially symmetric and radially 
    decreasing function.
\end{proof}

\begin{cor}
	Inspired by the Poincar\'{e} inequality, we have that the Sobolev norm $\left\| \cdot \right\|_{ W^{1,N, \tau} }$ is equal with Dirichlet norm $\left\| \nabla \cdot \right\|_{L^N}$. Then the concerntration- compactness principle for any bounded domains under Dirichlet norm is also correct for Sobolev norm.
\end{cor}

\begin{lem} \textbf{(Concentration-Compactness Principle for Domains with Finite Measure)}
	Let $0 \leq \beta < N$. We assume that $\{u_k\}_k \subseteq W_0^{1,N} \left( \Omega \right)$ such that $\left\| \nabla u_k \right\|_{L^N } =1$ and $u_k \rightharpoonup u \neq 0$ in $W_0^{1,N} \left( \Omega \right)$. If 
	\begin{flalign*}
		0< p < p \left( u \right):= \frac{1}{ \left( 1-  \left\| \nabla u \right\|_{L^N }^N \right)^{ \frac{1}{N - 1} } },
	\end{flalign*}
	then
	\begin{flalign*}
		\underset{k}{\sup} \int_{\Omega} \frac{1}{|x|^{\beta} } \Phi \cdot \mu_{\beta, 0} \left( p u_k \right) dx < \infty,
	\end{flalign*}
	where $\Phi \left( t \right) = e^t - \sum_{j=0}^{N-2} \frac{t^j}{j!}$. Furthermore, the constant $p \left( u \right)$ is sharp in the sense that there exists a sequence $ \{ u_k \}_k$ satisfying $\left\| \nabla u_k \right\|_{ L^N }^N =1$ and $u_k \rightharpoonup u \neq 0$ in $W_0^{1,N} \left( \Omega \right)$ such that the
	supremum is infinite for any $p \geq p \left(u \right)$.
\end{lem}

\begin{proof}
	\textbf{Case 1.} $\left\| \nabla u \right\|_{L^N} <1$. We assume by contradiction for some $p_1 < p \left( u \right)$, there holds
	\begin{flalign*}
		\underset{k}{\sup} \int_{\Omega} \frac{1}{|x|^{\beta} } \Phi \cdot \mu_{\beta, 0} \left( p_1 u_k \right) dx = + \infty.
	\end{flalign*}
    We also denote that
    \begin{flalign*}
    	\Omega_{k}^L := \left\lbrace x\in \Omega: u_k (x) \geq L \right\rbrace,
    \end{flalign*}
    where $L$ is a positive constant. Let $v_k := u_k -L$. Then we have
    \begin{flalign*}
    	u_k^{ \frac{N}{N-1} } \leq \left( 1+ \epsilon \right) v_k^{ \frac{N}{N-1} } + C \left( \epsilon, N \right) L^{ \frac{N}{N-1} }, 
    \end{flalign*}
    for any $\epsilon > 0$. We also have
    \begin{flalign*}
    	\int_{ \Omega} \frac{1}{|x|^{\beta}} \Phi \cdot \mu_{\beta,0} \left( p_1 u_k \right) dx & = \int_{ \Omega_k^L} \frac{1}{|x|^{\beta}} \Phi \cdot \mu_{\beta,0} \left( p_1 u_k \right) dx \\
    	& + \int_{ \Omega \setminus \Omega_k^L} \frac{1}{|x|^{\beta}} \Phi \cdot \mu_{\beta,0} \left( p_1 u_k \right) dx.
    \end{flalign*}
    Then we consider the second part,
    \begin{flalign*}
    	\int_{ \Omega \setminus \Omega_k^L} \frac{1}{|x|^{\beta}} \Phi \cdot \mu_{\beta,0} \left( p_1 u_k \right) dx & \leq \Phi \cdot \mu_{\beta,0} \left( p_1 L^{ \frac{N}{N-1} } \right) \int_{\Omega} \frac{1}{|x|^{\beta}} dx\\
    	& \leq C \left( L, N, \beta, |\Omega| \right).
    \end{flalign*}
    Then we have that
    \begin{flalign*}
    	\underset{k}{\sup} \int_{\Omega_k^L} \frac{1}{ |x|^{\beta} } \Phi \cdot \mu_{\beta,0} \left( p_1 u_k \right) dx = + \infty.
    \end{flalign*}
    On the other hand, 
    \begin{flalign*}
    	& \int_{\Omega_k^L } \frac{1}{|x|^{\beta} } \Phi \cdot \mu_{ \beta,0} \left( p_1 u_k \right) dx \leq \alpha_N \left( 1 - \frac{\beta}{N} \right) p_1 C \left( \epsilon, N \right) L^{ \frac{N}{N-1} } \times \\
        & \int_{ \Omega_k^L } \frac{1}{|x|^{\beta}} \exp \left\lbrace \alpha_N \left( 1 - \frac{\beta}{N} \right) p_1 \left( 1 + \epsilon \right) v_k^{ \frac{N}{N-1} } \right\rbrace,
    \end{flalign*}
    where $p_2 := \left( 1+ \epsilon \right) p_1 < p \left( u \right)$, then
    \begin{flalign*}
    	\underset{k}{\sup} \int_{ \Omega_k^L } \frac{1}{|x|^{\beta}} \exp \left\lbrace \alpha_N \left( 1 - \frac{\beta}{N} \right) p_2 v_k^{ \frac{N}{N-1} } \right\rbrace = + \infty.
    \end{flalign*}
    We also denote that
    \begin{flalign*}
    	& T^L \left( u \right) : = \min \left\lbrace L, u \right\rbrace ,\\
    	& T_L \left( u \right) : = u - T^L \left( u \right).
    \end{flalign*}
    There exists $L$ such that
    \begin{flalign*}
    	\frac{ 1 -  \left\| \nabla u \right\|_{L^N}^N }{ 1 - \left\| \nabla T^L \right\|_{L^N}^N } >  \left( \frac{p_2}{ p \left( u \right) } \right)^{ N-1 }.
    \end{flalign*}
    Then we have 
    \begin{flalign*}
    	\underset{k}{ \lim \sup } \int_{\Omega_k^L} \left| \nabla v_k \right|^N dx < \frac{1}{p_2^{N-1}}.
    \end{flalign*}
    If not, then up to a subsequence, one has
    \begin{flalign*}
    	\int_{\Omega_k^L} \left| \nabla v_k \right|^N dx & = \int_{\Omega} \left| \nabla T_L \left( u_k \right) \right|^N dx \geq \frac{1}{p_2^{N-1}} + o_k (1).
    \end{flalign*}
    Thus
    \begin{flalign*}
    	\frac{1}{p_2^{N-1}} + \int_{\Omega} \left| \nabla T^L \left(u_k \right) \right|^N dx + o_k (1) & \leq \int_{\Omega} \left| \nabla T_L \left(u_k \right) \right|^N dx + \int_{\Omega \setminus \Omega_k^L } \left| \nabla u_k \right|^N dx\\
    	& = \int_{\Omega_k^L} \left| \nabla u_k \right|^N dx + \int_{\Omega \setminus \Omega_k^L } \left| \nabla u_k \right|^N dx = 1.
    \end{flalign*}
    For any fixed $L>0$, $\left\lbrace T^L \left( u_k \right)\right\rbrace_k$ is also bounded in $W_0^{1,N} \left( \Omega \right)$. Hence, there exists a subsequence denoted $\{ u_k \}_k$ such that $T^L u_k \rightharpoonup T^L u$ in $W_0^{1,N} \left( \Omega \right)$ and $T^L u_k \rightarrow T^L u$ almost everywhere in $\Omega$. By the lower semicontinuity of the norm in $W_0^{1,N} \left( \Omega \right)$ and the above inequality, we have
    \begin{flalign*}
    	p_2 & \geq \frac{1}{ \left( 1- \underset{k \rightarrow \infty}{\lim \inf} \left\| \nabla T^L u_k \right\|_{L^N}^N \right)^{ \frac{1}{N-1} } }\\
    	& \geq \frac{1}{ \left( 1- \left\| \nabla T^L u \right\|_{L^N}^N \right)^{ \frac{1}{N-1} } }.
    \end{flalign*}
    On the other hand, we have
    \begin{flalign*}
    	p_2 & \geq \frac{1}{ \left( 1-  \left\| \nabla T^L u \right\|_{L^N}^N \right)^{ \frac{1}{N-1} } }\\
    	& > \frac{p_2}{p \left( u \right) } \frac{1}{ \left( 1- \left\| \nabla u \right\|_{L^N}^N \right)^{ \frac{1}{N-1} } }\\
    	& = p_2,
    \end{flalign*}
    which is a contradiction. Therefore
    \begin{flalign*}
    	\underset{k}{\sup} \int_{\Omega_k^L} \left| \nabla v_k \right|^N dx < \frac{1}{p_2^{ N-1 } }.
    \end{flalign*}
    Then we have 
    \begin{flalign*}
    	\underset{k}{\sup} \int_{\Omega_k^L} \frac{1}{|x|^{\beta}} \exp \left\lbrace \alpha_N \left(1 - \frac{\beta}{N} \right) p_2 v_k^{ \frac{N}{N-1} } \right\rbrace < \infty,
    \end{flalign*}  
    which is also a contradiction. The proof is ﬁnished in this case.
    
    \textbf{Case 2.} $\left\| \nabla u \right\|_{L^N}^N =1$. We also assume that
    \begin{flalign*}
    	\underset{k}{\sup} \int_{\Omega_k^L} \frac{1}{|x|^{\beta}} \exp \left\lbrace \alpha_N \left(1 - \frac{\beta}{N} \right) p_2 v_k^{ \frac{N}{N-1} } \right\rbrace = \infty,
    \end{flalign*}
    where $p_2 := p_1 \left( 1+ \epsilon \right)$. Then, we have
    \begin{flalign*}
    	\underset{k}{\lim \sup} \int_{\Omega_k^L} \left| \nabla v_k \right|^N dx =  \underset{k}{\lim \sup} \int_{\Omega} \left| \nabla T_L u_k \right|^N dx \geq \frac{1}{p_2^{ N-1 } },
    \end{flalign*}
    thus,
    \begin{flalign*}
    	\left\| \nabla T^L u \right\|^N_{L^N} & \leq \underset{k}{ \lim \inf} \int_{\Omega} \left| \nabla T^L u_k \right|^N dx \\
    	& = 1 - \underset{k}{\lim \sup} \int_{\Omega} \left| \nabla T_L u_k \right|^N dx \\
    	& \leq 1 - \frac{1}{p_2^{N-1}}.
    \end{flalign*}
    On the other hand, we can take results as follows for large $L>0$,
    \begin{flalign*}
    	\left\| \nabla T^L u \right\|^N_{L^N} > 1 - \frac{1}{2} \frac{1}{p_2^{N-1}},
    \end{flalign*}
    which is contradiction, and the proof is finished in this case. We may show that the constant $p\left( u \right)$ is sharp. That is, there exists a sequence $\{ w_k \}_k \subset W_0^{1,N} \left( \Omega \right)$ such that
    \begin{flalign*}
    	\underset{k}{\sup} \int_{\Omega} \frac{1}{|x|^{\beta} } \exp \left\lbrace \alpha_N \left( 1- \frac{\beta}{N} \right) p_1 w_k^{ \frac{N}{N-1} }\right\rbrace = + \infty.
    \end{flalign*}
    We define the function $\{w_k \}_k$ as
    \begin{flalign*}
    	w_k (x) := 
    	\begin{cases}
    		& N^{ \frac{N}{N-1} } \omega_{N-1}^{ - \frac{1}{N} } k^{ \frac{N-1}{N} };~ |x| \in [0, re^{ - \frac{k}{N} } ]; \\
    		& N^{ \frac{1}{N} } \omega_{N-1}^{ - \frac{1}{N} } \ln \left( \frac{r}{|x|} \right) k^{ - \frac{1}{N} };~ |x| \in [re^{ -\frac{k}{N} }, r] ;\\
    		& 0; ~ |x| \in [r, 1],
    	\end{cases}
    \end{flalign*}
    where $\omega_{N-1}$ is the measure of unit sphere on $\mathbb{R}^N$. It is obvious that $ w_k \in W_0^{1,N} \left( \Omega \right)$ with $\left\| w_k \right\|_{L^N} =1$, and $w_k \rightharpoonup 0$ in $W_0^{1,N} \left( \Omega \right)$. Let $R := 3r$, we define
    \begin{flalign*}
    	u= 
    	\begin{cases}
    		& A, ~ |x| \in [0, \frac{2}{3} R];\\
    		& 3A - \frac{3A}{R} |x|, ~ |x| \in [\frac{2}{3}R, R],\\
    		& 0, ~ |x| \in [R, + \infty],
    	\end{cases}
    \end{flalign*}
    where $A >0$ is a constant such that $\left\| \nabla u \right\|_{L^N} = \delta <1$. Letting
    \begin{flalign*}
    	u_k = u + \left( 1 - \delta^N \right)^{ \frac{1}{N} } w_k.
    \end{flalign*}
    Then we have 
    \begin{flalign*}
    	\left\| \nabla u_k \right\|_{L^N}^N & = \left\| \nabla u \right\|_{L^N}^N + \left( 1- \delta^N \right)\\
    	& =1.
    \end{flalign*}
    Moreover, we have that
    \begin{flalign*}
    	u_k \rightharpoonup u 
    \end{flalign*}
    as $ k \rightarrow \infty$ in $W_0^{1,N} \left( \Omega \right)$. Also, we have
    \begin{flalign*}
    	& \int_{\Omega} \frac{1}{|x|^{\beta}} \exp \left\lbrace \alpha_N \left( 1 - \frac{\beta}{N} \right) p \left( u \right) u_k^{ \frac{N}{N-1} } \right\rbrace dx \\
    	& \geq \int_{ \mathbb{B}_{ r \exp \left\lbrace - \frac{k}{N} \right\rbrace  } } \frac{1}{|x|^{\beta}} \exp \left\lbrace \alpha_N \left( C + \left( 1 - \frac{\beta}{N} \right) w_k \right)^{ \frac{N}{N-1} } \right\rbrace dx\\
    	& \geq C^{\prime \prime} \exp \left\lbrace \alpha_N \left( C^{\prime} + \left(  \left( 1 - \frac{\beta}{N} \right) k \right)^{ \frac{N-1}{N } } \right)^{ \frac{N}{N-1} } - \left( 1 - \frac{\beta}{N} \right) k \right\rbrace\\
    	& \rightarrow + \infty,
    \end{flalign*}
    for some constants $C$, $C^{\prime}$, $C^{\prime \prime}$ and the theorem is finished.
\end{proof}

\begin{lem} \cite{27}
	If the sequence $\{u_k\}_k \subset W^{1,N} \left( \mathbb{R}^N \right)$ convergent  strongly, then there exists subsequence denoted $\{u_k\}_k$ and $u_0 \in W^{1,N} \left( \mathbb{R}^N \right)$ such that $\left| u_k \right| \leq \left| u_0 \right|$ almost everywhere in $\mathbb{R}^N$.
\end{lem}

\section{Blow-up Analysis}
Let $ \{ u_k \}_k \subseteq W_0^{1,N} \left( \mathbb{B} \right)$ be a maximizing sequence for the supremum metioned in Theorem \ref{thm: 2.1}. Then we assume that $u_k \rightharpoonup u_0$ in $W_0^{1,N} \left( \mathbb{B} \right)$. 

\begin{thm}
	The function $u_0$ mentioned above is the extremal function of inequality; This is, 
	\begin{flalign*}
		\int_{\mathbb{B}} \frac{1}{|x|^{\beta} } \Psi \cdot \mu_{\beta, 0} \left(u_0 \right) dx & = 
		\underset{u \in W_0^{1,N} \left( \mathbb{B} \right) \setminus \{0\}, \left\|u \right\|_{ W^{1,N, \tau} } \leq 1  }{\sup} \int_{\mathbb{B}} \frac{1}{|x|^{\beta} } \Psi \cdot \mu_{\beta, 0 } \left(u \right) dx\\
		& =  \underset{k \rightarrow \infty}{\lim} \int_{\mathbb{B}} \frac{1}{|x|^{\beta} } \Psi \cdot \mu_{\beta, \delta_k} \left( u_k \right) dx.
	\end{flalign*}
\end{thm}
It is clear that $\left\| u \right\|_{ W^{1,N, \tau} } = 1$. Then we consider the condition that $\left\| u\right\|_{ W^{1,N, \tau} } <1$. We also denote that 
\begin{flalign*}
	c_k := u_k (0) = \underset{x \in \mathbb{B}}{\sup} |u_k| = \underset{x \in \mathbb{B} }{\sup} u_k.
\end{flalign*}
We have the two cases to analyze,\\
(i.). $\{c_k \}_k$ is a bounded sequence.\\
(ii.). there exists a subsequence denoted $\{ u_k \}_k$ such that $c_k \rightarrow + \infty$ as $k \rightarrow  \infty$.\\
The maximizing sequence $\{u_k\}_k$ for the inequality satisfies the following Euler-Lagrange equation,
\begin{flalign*}
	\begin{cases}
		& - \operatorname{div} \left( \left| \nabla u_k \right|^{N-2} \cdot \nabla u_k \right) + \tau u_k^{ N-1} = \frac{1}{\lambda_k} |x|^{ - \beta} u_k^{ \frac{1}{N-1} } \Psi^{\prime} \cdot \mu_{\beta, \delta_k} \left( u_k \right),\\
		& u_k \in W_0^{1,N} \left( \mathbb{B} \right), ~ \left\| u_k \right\|_{ W^{1,N, \tau} } =1,\\
		& \lambda_k = \int_{\mathbb{B} } \frac{1}{|x|^{\beta} } u_k^{ \frac{N}{N-1} } \Psi^{\prime} \cdot \mu_{\beta, \delta_k} \left( u_k \right) dx.
	\end{cases}
\end{flalign*}

\begin{lem}
	\begin{flalign*}
		\underset{k}{\inf} \lambda_k >0.
	\end{flalign*}
\end{lem}

\begin{proof}
	If $\lambda_k \rightarrow 0$ as $k \rightarrow \infty$, with the fact that $\Psi (t) \leq \Psi^{\prime} (t) t$, then we have 
	\begin{flalign*}
		\int_{\mathbb{B}} \frac{1}{|x|^{\beta}} \Psi \cdot \mu_{\beta, \delta_k} (u_k) dx & \leq C \int_{\mathbb{B}} \frac{1}{|x|^{\beta}} u_k^{ \frac{N}{N-1} } \Psi^{\prime} \cdot \mu_{\beta, \delta_k} (u_k) dx\\
		& \rightarrow 0.
	\end{flalign*} 
    This means that the supremum of the inequality is $0$, which is impossible.
\end{proof}

\textbf{Case 1.} $ \{u_k\}_k$ is bounded.

\begin{lem}
	If the sequence $\{u_k\}_k$ is bounded, the supremum of the subcritical inequality is attained. Furthermore, the extremal function can be attained by a radial function. 
\end{lem}

\begin{proof}
	We let that
	\begin{flalign*}
		\Psi \cdot \mu_{\beta, \delta} \left( u \right) := \Psi \left( \left( \alpha_N \left( 1 - \frac{\beta}{N} \right)- \delta \right) \left| u \right|^{ \frac{N}{N-1} } \right),
	\end{flalign*}
    \begin{flalign*}
    	\Psi \cdot \mu_{\beta, 0} \left( u \right) := \Psi \left( \alpha_N \left( 1- \frac{\beta}{N} \right) \left| u \right|^{ \frac{N}{N-1} } \right).
    \end{flalign*}
	Letting 
	\begin{flalign*}
		I_k := \left| \int_{ \mathbb{B} } \frac{1}{|x|^{\beta} } \Psi \cdot \mu_{ \beta, \delta_k } \left( u_k \right) - \frac{1}{|x|^{\beta} } \Psi \cdot \mu_{\beta,0} \left( u_0 \right) dx \right|.
	\end{flalign*}
    We can consider the estimate as follows,
    \begin{flalign*}
    	I_k & \leq \left| \int_{ \mathbb{B}_L } \frac{1}{|x|^{\beta} } \Psi \cdot \mu_{ \beta, \delta_k } \left( u_k \right) - \frac{1}{|x|^{\beta} } \Psi \cdot \mu_{\beta,0} \left( u_0 \right) dx \right|\\
    	& + \left| \int_{ \mathbb{B} \setminus \mathbb{B}_L } \frac{1}{|x|^{\beta} } \Psi \cdot \mu_{ \beta, \delta_k } \left( u_k \right) dx \right| + \left| \int_{\mathbb{B} \setminus \mathbb{B}_L } \frac{1}{|x|^{\beta} } \Psi \cdot \mu_{\beta,0} \left( u_0 \right) dx \right|,
    \end{flalign*}
    where $0 < L <1$. From the mean value Theorem, we have 
    \begin{flalign*}
    	\frac{1}{|x|^{\beta} } \left( \Psi \cdot \mu_{\beta, \delta_k } \left( u_k \right) - \Psi \cdot \mu_{\beta, 0} \left( u_0 \right)  \right) & = \frac{1}{|x|^{\beta} } \left( \Psi \cdot \mu_{\beta, \delta_k } \left( u_k \right) - \Psi \cdot \mu_{\beta, \delta_k} \left( u_0 \right)  \right) \\
    	& + \frac{1}{|x|^{\beta} } \left( \Psi \cdot \mu_{\beta, \delta_k } \left( u_0 \right) - \Psi \cdot \mu_{\beta, 0} \left( u_0 \right)  \right).
    \end{flalign*}
    Then, 
    \begin{flalign*}
    	& \frac{1}{|x|^{\beta} } \left( \Psi \cdot \mu_{\beta, \delta_k } \left( u_k \right) - \Psi \cdot \mu_{\beta, \delta_k} \left( u_0 \right)  \right)\\
        & = \frac{1}{|x|^{\beta} } \Phi \left( \theta^{\prime} \right) \left( \alpha_N \left( 1 - \frac{\beta}{N} \right)- \delta_k \right) \left( \left|u_k \right|^{ \frac{N}{N-1} } - \left|u_0 \right|^{ \frac{N}{N-1} } \right)\\
        & \leq \frac{1}{|x|^{\beta}} \max \left\lbrace  \Phi \cdot \mu_{\beta, \delta_k } \left( u_k \right),  \Phi \cdot \mu_{\beta, \delta_k } \left( u_0 \right) \right\rbrace \times\\
        & \left( \alpha_N \left( 1 - \frac{\beta}{N} \right)- \delta_k \right) \left( \left|u_k \right|^{ \frac{N}{N-1} } - \left|u_0 \right|^{ \frac{N}{N-1} } \right),
    \end{flalign*}
    where $ \theta^{\prime}$ lies between $\left( \alpha_N \left( 1 - \frac{\beta}{N} \right)- \delta_k \right) \left|u_k \right|^{ \frac{N}{N-1} }$ and $\left( \alpha_N \left( 1 - \frac{\beta}{N} \right)- \delta_k \right) \left|u_0 \right|^{ \frac{N}{N-1} }$. On the other hand, 
    \begin{flalign*}
    	& \frac{1}{|x|^{\beta} } \left( \Psi \cdot \mu_{\beta, \delta_k } \left( u_0 \right) - \Psi \cdot \mu_{\beta, 0} \left( u_0 \right)  \right)
    	= \frac{1}{|x|^{\beta} } \Phi \left( \theta^{\prime \prime} \right) \alpha_N \delta_k  \left|u_0 \right|^{ \frac{N}{N-1} }\\
    	& \leq \frac{1}{|x|^{\beta} } \max \left\lbrace \Phi \cdot \mu_{\beta, \delta_k } \left( u_0 \right), \Phi \cdot \mu_{\beta, 0 } \left( u_0 \right) \right\rbrace \alpha_N \delta_k \left| u_0 \right|^{ \frac{N}{N-1} }.
    \end{flalign*}
    where $ \theta^{\prime \prime}$ lies between $\left( \alpha_N \left( 1 - \frac{\beta}{N} \right)- \delta_k \right) \left|u_0 \right|^{ \frac{N}{N-1} }$ and $\left( \alpha_N \left( 1 - \frac{\beta}{N} \right)- \delta_k \right) \left|u_0 \right|^{ \frac{N}{N-1} }$. With the result metioned in \cite{14},
    \begin{flalign*}
    	\int_{ \mathbb{B}_L } \frac{1}{|x|^{ p \beta} } \Phi^p \left( \theta^{\prime} \right) dx & \leq \int_{ \mathbb{B}_L } \frac{1}{|x|^{ p \beta} } \Phi \left( p \theta^{\prime} \right) dx\\
    	& \leq \int_{ \mathbb{B} } \frac{1}{|x|^{ p \beta} } \Phi \cdot \mu_{\beta, \delta_k } \left( p u_k \right) dx + \int_{ \mathbb{B} } \frac{1}{|x|^{ p \beta} } \Phi \cdot \mu_{\beta, \delta_k } \left( p u_0 \right) dx\\
    	& \leq C \left( N, \beta, p \right) < \infty.
    \end{flalign*}
    From the concentration-compactness principle, we have 
    \begin{flalign*}
    	\int_{ \mathbb{B}_L } \frac{1}{|x|^{ p \beta} } \Phi^p \left( \theta^{\prime \prime} \right) dx & \leq \int_{ \mathbb{B}_L } \frac{1}{|x|^{ p \beta} } \Phi \left( p \theta^{\prime \prime} \right) dx\\
    	& \leq \int_{ \mathbb{R}^N } \frac{1}{|x|^{ p \beta} } \Phi \cdot \mu_{\beta, \delta_k } \left( p u_0 \right) dx + \int_{ \mathbb{R}^N } \frac{1}{|x|^{ p \beta} } \Phi \cdot \mu_{\beta, 0 } \left( p u_0 \right) dx\\
    	& \leq C \left( N, \beta, p \right) < \infty.
    \end{flalign*}
    With the estimates above and the facts that $u_k \rightarrow u_0$ in $L^p_{loc} \left( \mathbb{B} \right)$ for any $p>0$, then we have
    \begin{flalign*}
    	\underset{k \rightarrow \infty}{\lim} \int_{\mathbb{B}_L} \frac{1}{|x|^{\beta} } \Psi \cdot \mu_{\beta, \delta_k } \left( u_k \right) dx = \int_{\mathbb{B}_L} \frac{1}{|x|^{\beta}} \Psi \cdot \mu_{\beta,0} \left( u_0 \right) dx.
    \end{flalign*} 
    Since the bounded of $\{ u_k \}_k$ and stand elliptic estimate, we have $u_k \rightarrow u_0$ in $C^{1,\theta} \left( \mathbb{B} \right)$ for some $\theta \in \left(0,1 \right)$. Also, since $u_k$ is radially decreasing function, we have
    \begin{flalign*}
    	u_k^N \left( L \right) \left| \mathbb{B}_L \right| \leq \int_{\mathbb{B}_L} u_k^N dx \leq 1.
    \end{flalign*}
    Thus we can find $L>0$ such that $u_k \leq \epsilon$ for all $\mathbb{B} \setminus \mathbb{B}_L$ , and we have
    \begin{flalign*}
    	\int_{ \mathbb{B} \setminus \mathbb{B}_L } \frac{1}{|x|^{\beta}} \Psi \cdot \mu_{\beta, \delta_k } \left( u_k \right) dx 
    	& \leq C \int_{ \mathbb{B} \setminus \mathbb{B}_L } u_k^{ \frac{N^2}{N-1} } dx \leq \epsilon \int_{\mathbb{B}} u_k^N dx .
    \end{flalign*}
    On the other hand, we have 
    \begin{flalign*}
    	\int_{\mathbb{B} \setminus \mathbb{B}_L} \frac{1}{|x|^{\beta}} \Psi \cdot \mu_{\beta,0} \left( u_0 \right) dx \leq \epsilon,
    \end{flalign*}
    for large enough $L>0$. Thus the result is completed.
\end{proof}

\textbf{Case 2.} $c_k \rightarrow +\infty$.  We define 
\begin{flalign*}
	& r_k^N := \frac{ \lambda_k }{ c_k^{ \frac{N}{N-1} } e^{ \nu_k c_k^{ \frac{N}{N-1} } } },\\
	& \nu_k : = \alpha_N \left( 1 - \frac{\beta}{N} \right) - \delta_k.
\end{flalign*}

\begin{lem}
	\begin{flalign*}
		& r_k^N e^{ \frac{\nu_k}{2} c_k^{ \frac{N}{N-1} } } \rightarrow 0,\\
		& r_k^N \rightarrow 0,
	\end{flalign*}
    as $k \rightarrow \infty$.
\end{lem}

\begin{proof}
	Form the definition, we have
	\begin{flalign*}
		r_k^N e^{ \frac{\nu_k}{2} c_k^{ \frac{N}{N-1} } } & = c_k^{ - \frac{N}{N-1} } e^{ - \frac{1}{2} \left( \alpha_N \left( 1 - \frac{\beta}{N} \right)- \delta_k \right) c_k^{ \frac{N}{N-1} } } \int_{ \mathbb{B} } \frac{1}{|x|^{\beta}} u_k^{ \frac{N}{N-1} } \Psi^{\prime} \cdot \mu_{\beta, \delta_k } \left( u_k \right) dx.
	\end{flalign*}
    For any $0<L <1$, we have
    \begin{flalign*}
    	r_k^N e^{ \frac{\nu_k}{2} c_k^{ \frac{N}{N-1} } } & = c_k^{ - \frac{N}{N-1} } e^{ - \frac{1}{2} \left( \alpha_N \left( 1 - \frac{\beta}{N} \right)- \delta_k \right) c_k^{ \frac{N}{N-1} } }\\
    	& \left( \int_{ \mathbb{B}_L } +  \int_{ \mathbb{B} \setminus \mathbb{B}_L} \right) \frac{1}{|x|^{\beta}} u_k^{ \frac{N}{N-1} } \Psi^{\prime} \cdot \mu_{\beta, \delta_k } \left( u_k \right) dx.
    \end{flalign*}
    Note that
    \begin{flalign*}
    	\int_{ \mathbb{B} \setminus \mathbb{B}_L} \frac{1}{|x|^{\beta}} u_k^{ \frac{N}{N-1} } \Psi^{\prime} \cdot \mu_{\beta, \delta_k } \left( u_k \right) dx & \leq \int_{ \mathbb{B} \setminus \mathbb{B}_L} u_k^{ \frac{N}{N-1} } \Psi^{\prime} \cdot \mu_{\beta, \delta_k } \left( u_k \right) dx\\
    	& = \sum_{ j= N-1}^{\infty} \frac{\nu_k^j}{j!} \int_{ \mathbb{B} \setminus \mathbb{B}_L} \left| u_k \right|^{ \frac{N}{N-1} \left( j+1 \right) } dx.
    \end{flalign*}
     By the Radial Lemma, for any $r>0$, we have
    \begin{flalign*}
    	\left| u_k (r) \right| \leq \left( \frac{N}{\omega_{N-1}} \right)^{ \frac{1}{N} } \left\| u_k \right\|_{L^N} \frac{1}{r} \leq \frac{ C \left( N \right) }{r}.   
    \end{flalign*}
    Then we have 
    \begin{flalign*}
    	\int_{ \mathbb{B} \setminus \mathbb{B}_L} \frac{1}{|x|^{\beta}} u_k^{ \frac{N}{N-1} } \Psi^{\prime} \cdot \mu_{\beta, \delta_k } \left( u_k \right) dx \leq C \left( L \right).
    \end{flalign*}
    Also, from $\left\| \nabla \left( u_k - u_k (L) \right) \right\|_{L^N}^N \leq 1$ and classical Moser-Trudinger inequality, we have
    \begin{flalign} \label{eq: 3.1}
    	\int_{ \mathbb{B}_L } \frac{1}{|x|^{\beta}} e^{ \alpha_N \left( 1 - \frac{\beta}{N} \right) \left| u_k - u_k \left( L \right) \right|^{ \frac{N}{N-1} } } dx \leq C \left( L \right).
    \end{flalign}
    For any $p < \alpha_N \left( 1- \frac{\beta}{N} \right)$, there exists a constant $C (p) >0$ such that
    \begin{flalign*}
    	p u_k^{ \frac{N}{N-1} } \leq \alpha_N \left( 1- \frac{\beta}{N} \right) \left| u_k - u_k \left( L \right) \right|^{ \frac{N}{N-1} } + C (p).
    \end{flalign*}
    Then, \eqref{eq: 3.1} equals with 
    \begin{flalign*}
    	\int_{\mathbb{B}_L} \frac{1}{|x|^{\beta}} e^{ p u_k^{ \frac{N}{N-1} } } dx \leq C(L,p).
    \end{flalign*}
    Then there exists a constant $C = C \left( L \right)$ such that
    \begin{flalign*}
    	& c_k^{ - \frac{N}{N-1} } e^{ - \frac{\nu_k}{2} c_k^{ \frac{N}{N-1} } } \int_{ \mathbb{B}_L} \frac{1}{|x|^{\beta}} u_k^{ \frac{N}{N-1} } e^{ \nu_k u_k^{ \frac{N}{N-1} } } dx\\
    	& \leq c_k^{ - \frac{N}{N-1} } \int_{ \mathbb{B}_L} \frac{1}{|x|^{\beta}} u_k^{ \frac{N}{N-1} } e^{ \frac{\nu_k}{2} u_k^{ \frac{N}{N-1} } } dx\\
    	& \leq C (L).
    \end{flalign*}
   Then,
    \begin{flalign*}
    	\int_{ \mathbb{B}_L} \frac{1}{|x|^{\beta}} u_k^{ \frac{N}{N-1} } \Psi^{\prime} \cdot \mu_{\beta, \delta_k } \left( u_k \right) dx \leq C \left( L \right).
    \end{flalign*}
   Since $c_k \rightarrow + \infty$, then the result is completed.
\end{proof}

\begin{cor}
	\begin{flalign*}
		& u_k \rightharpoonup 0, ~ W_0^{1,N} \left( \mathbb{B} \right),\\
		& \nu_k \rightarrow \alpha_N \left( 1- \frac{\beta}{N} \right).
	\end{flalign*}
\end{cor}

In order to use blow-up analysis, we denote that
\begin{flalign*}
	& \psi_k (x) := \frac{u_k \left( r_k^{ \frac{N}{N- \beta} } x \right) }{c_k},\\
	& \phi_k (x) := \frac{N}{N-1} \alpha_N c_k^{ \frac{1}{N-1} } \left( u_k \left( r_k^{ \frac{N}{N- \beta} } x \right) - c_k \right),
\end{flalign*}
the functions are defined on the $\Omega_k := \left\lbrace x\in \mathbb{R}^N: ~ r_k^{ \frac{N}{N- \beta} } x \in \mathbb{B} \right\rbrace $.

\begin{lem}
	We have 
	\begin{flalign*}
		& \psi_k \rightarrow \psi_0 =1, ~ C^1_{loc} \left( \mathbb{B} \setminus \{0\} \right) \cap C^0_{loc} \left( \mathbb{B} \right);\\
		& \phi_k \rightarrow \phi_0,~ C^1_{loc} \left( \mathbb{B} \setminus \{0\} \right) \cap C^0_{loc} \left( \mathbb{B} \right),
	\end{flalign*}
    where 
    \begin{flalign*}
    	\phi_0 (x) = - \frac{N-1}{ \alpha_N \left( 1- \frac{\beta}{N} \right) } \ln \left( 1 + \frac{\alpha_N}{ N^{ \frac{N}{N-1}  } \left( 1 - \frac{\beta}{N} \right)^{ \frac{1}{N-1} } } |x|^{ \frac{N - \beta}{N-1} } \right).
    \end{flalign*}
    Moreover, 
    \begin{flalign*}
    	\int_{\mathbb{B}} \frac{1}{|x|^{\beta}} e^{ \frac{N}{N-1} \alpha_N \left( 1 - \frac{\beta}{N} \right) \phi_0 } dx =1.
    \end{flalign*}
\end{lem}

\begin{proof}
	From reference \cite{14}, we have 
	\begin{flalign*}
		\psi_k \rightarrow \psi_0 =1, ~ C^1_{loc} \left( \mathbb{B} \setminus \{0\} \right) \cap C^0_{loc} \left( \mathbb{B} \right).
	\end{flalign*}
    Also, we have that $\psi_0$ is a distribution solution of 
    \begin{flalign*}
    	 -\operatorname{div} \left( \left| \nabla \psi_0 \right|^{N-2} \cdot \nabla \psi_0 \right) = 0
    \end{flalign*}
     in $\mathbb{B}$. Then we have $ \psi_0 =1$.
    
    On the other hand, we have that $-\operatorname{div} \left( \left| \nabla \phi_k \right|^{N-2} \cdot \nabla \phi_k \right)$ is bounded in $L^p \left( \mathbb{B}_R \right)$ for some $p>1$, and $\phi_k \geq 0$. Then we have that $\phi_k$ is uniformly bounded in $\mathbb{B}_R$.  While, we have $-\operatorname{div} \left( \left| \nabla \phi_k \right|^{N-2} \cdot \nabla \phi_k \right) \in L^{\infty} \left( \mathbb{B}_R \setminus \mathbb{B}_{r} \right)$ for some $r>0$, then we have that $\phi_k$ is bounded in $C^{1, \theta} \left( \mathbb{B}_{ \frac{R}{2} } \setminus \mathbb{B}_{2r} \right)$ for some $0< \theta <1$. Therefore, there exists a subsequence denoted $\phi_k$ and $\phi_0$ such that $ \phi_k \rightarrow \phi_0$ in $C^1_{loc} \left( \mathbb{B} \setminus \{0\} \right) \cap C^0_{loc} \left( \mathbb{B} \right) $.  Olso, we have 
    \begin{flalign*}
    	0 & \leq e^{ - \nu_k c_k^{ \frac{N}{N-1} } } \sum_{j=0}^{N-2} \frac{ \nu_k^j \overline{u}_k^{ j \frac{N}{N-1} } }{j!} \leq e^{ - \nu_k c_k^{ \frac{N}{N-1} } } \sum_{j=0}^{N-2} \frac{ \nu_k^j c_k^{ j \frac{N}{N-1} } }{j!} = o_{k} (1),
    \end{flalign*}
    is correct on $\mathbb{B}_R$ for any $R>0$. In addition, by the mean value theory, we have
    \begin{flalign*}
    	\overline{u}_k^{ \frac{N}{N-1} } - c_k^{ \frac{N}{N-1} } & = \frac{N}{N-1} \theta_k^{ \frac{1}{N-1} } \left( \overline{u}_k - c_k \right)\\
    	& = \frac{N}{N-1} \phi_0 + o_k (1).
    \end{flalign*}
    Then we have
    \begin{flalign*}
    	e^{ - \nu_k c_k^{ \frac{N}{N-1} } } \Psi^{ \prime} \cdot \mu_{\beta, \delta_k } \left( \overline{u}_k \right) = e^{ \alpha_N \left( 1 - \frac{\beta}{N} \right) \frac{N}{N-1} \phi_0 } + o_k (1).
    \end{flalign*}
    Furthermore, we have
    \begin{flalign*}
    	\begin{cases}
    		& - \operatorname{div} \left( \left| \nabla \phi_0 \right|^{N-2} \nabla \phi_0 \right) = \frac{ e^{ \alpha_N \left( 1 - \frac{\beta}{N} \right) \frac{N}{N-1} \phi_0} }{|x|^{\beta} } , ~ \mathbb{B};\\
    		& \phi_0 (0) = \underset{x \in \mathbb{B}}{\sup} \phi_0 =0.
    	\end{cases}
    \end{flalign*}
    Since $\phi_k$ is decreasingly symmetric on $ \mathbb{B}$. Then $\phi_0$ is also decreasingly symmetric on $ \mathbb{B}$. Then it is easy to see that
    \begin{flalign} \label{eq: 3.2}
    	\int_{\mathbb{B}} \frac{1}{|x|^{\beta}} e^{ \frac{N}{N-1} \alpha_N \left( 1 - \frac{\beta}{N} \right) \phi_0 } dx =1.
    \end{flalign}
\end{proof}

We also denote that 
\begin{flalign*}
	u_k^A :=  \min \left\lbrace u_k, ~ \frac{c_k}{A} \right\rbrace ,~ A>1.
\end{flalign*}

\begin{lem} \label{lem: 3.1}
	\begin{flalign*}
		\underset{k \rightarrow \infty}{\lim \sup} \int_{ \mathbb{B} } \left| \nabla u_k^A \right|^N + \tau \left| u_k^A \right|^N dx \leq \frac{1}{A}.
	\end{flalign*}
\end{lem}
\begin{proof}
	Let 
	\begin{flalign*}
		I_{1,k} := \int_{\mathbb{B}} \left| \nabla \left( u_k - \frac{c_k}{A} \right)^+ \right|^N + \tau \left( u_k - \frac{c_k}{A} \right)^+ u_k^{N-1} dx,
	\end{flalign*}
    \begin{flalign*}
    	I_{2,k} := \tau \int_{\mathbb{B}} \left( u_k - \frac{c_k}{A} \right)^+ u_k^{N-1} dx,
    \end{flalign*}
    \begin{flalign*}
    	I_{3,k} := \tau \int_{ \left\lbrace u_k > \frac{c_k}{A} \right\rbrace  } u_k^N dx,
    \end{flalign*}
    \begin{flalign*}
    	I_{4,k} := \tau \int_{ \left\lbrace u_k > \frac{c_k}{A} \right\rbrace  } \left| u_k^A \right|^N dx.
    \end{flalign*}
    Then we have that
    \begin{flalign*}
    	\underset{k \rightarrow \infty}{\lim \sup} \int_{ \mathbb{B}} \left| \nabla u_k^A \right|^N + \tau \left| u_k^A \right|^N dx = 1- I_{1,k} +I_{2,k} - I_{3,k} + I_{4,k}.
    \end{flalign*}
    Also we have 
    \begin{flalign*}
    	\left| \left\lbrace x \in \mathbb{R}^N: u_k \geq \frac{c_k}{A} \right\rbrace  \right| \left( \frac{c_k}{A} \right)^N = \int_{ \left\lbrace u_k > \frac{c_k}{A} \right\rbrace  } \left( \frac{c_k}{A} \right)^N dx & \leq \int_{ \left\lbrace u_k > \frac{c_k}{A} \right\rbrace } u_k^N dx\\
    	& \leq 1.
    \end{flalign*}
    \begin{flalign*}
    	\left| \left\lbrace x \in \mathbb{R}^N: u_k \geq \frac{c_k}{A} \right\rbrace  \right| \leq \frac{A^N}{c_k^N} \rightarrow 0
    \end{flalign*}
    as $k \rightarrow \infty$. Then we can find a sequence $\{ d_k \}_k$ such that $d_k \rightarrow 0^+$ with
    \begin{flalign*}
    	\left\lbrace x \in \mathbb{R}^N: u_k \geq \frac{c_k}{A} \right\rbrace  \subset \mathbb{B}_{d_k}.
    \end{flalign*}
    Using
    \begin{flalign*}
    	& u_k \rightharpoonup u, ~ W_0^{1,N} \left( \mathbb{B} \right);\\
    	& u_k \rightarrow u, ~ L^p_{loc} \left( \mathbb{B} \right)
    \end{flalign*}
    for any $p>1$, and any $R >0$, there exists $h_R (x) \in L^p_{loc} \left( \mathbb{B}_R \right)$ such that $u(x) \leq \left| h_R (x) \right|$ almost everywhere in $\mathbb{B}_R$. Then, with dominated convergence theorem, we have
    \begin{flalign*}
    	\underset{k \rightarrow \infty}{ \lim} \int_{ \left\lbrace u_k > \frac{c_k}{A} \right\rbrace } \left| u_k^A \right|^p dx =0,
    \end{flalign*}
    and 
    \begin{flalign*}
    	\underset{k \rightarrow \infty}{ \lim} \int_{ \left\lbrace u_k > \frac{c_k}{A} \right\rbrace } u_k^p dx =0.
    \end{flalign*}  
    Therefore, $I_{2,k} \rightarrow 0$, $I_{3,k} \rightarrow 0$ and $I_{4,k} \rightarrow 0$. We also test the Euler-Lagrange equation with $\left( u_k - \frac{c_k}{A} \right)^+$, setting $L_k = r_k^{ \frac{1}{1 - \frac{\beta}{N} } } L$, and we have
    \begin{flalign*}
    	I_{1,k} & = \int_{\mathbb{B}} \left( u_k - \frac{c_k}{A} \right)^+ \frac{1}{\lambda_k} |x|^{- \beta} u_k^{ \frac{1}{N-1} } \Psi^{\prime} \cdot \mu_{\beta, \delta_k} \left( u_k \right) dx\\
    	& \geq \int_{ \mathbb{B}_{L_k} } \left( u_k - \frac{c_k}{A} \right)^+ \frac{1}{\lambda_k} |x|^{- \beta} u_k^{ \frac{1}{N-1} } \Psi^{\prime} \cdot \mu_{\beta, \delta_k} \left( u_k \right) dx.
    \end{flalign*}
    On the other hand, we have
    \begin{flalign*}
    	\sum_{j=0}^{N-2} \int_{ \mathbb{B}_{L_k} } \left( u_k - \frac{c_k}{A} \right)^+ \frac{1}{\lambda_k} |x|^{- \beta} u_k^{ \frac{1}{N-1} } \frac{\nu_k^j u_k^{ \frac{Nj}{N-1} }}{j!} dx = o_k(1).
    \end{flalign*}
    \begin{flalign*}
    	I_{1,k} & = \int_{ \mathbb{B}_{L_k} } \left( u_k - \frac{c_k}{A} \right)^+ \frac{1}{\lambda_k} |x|^{- \beta} u_k^{ \frac{1}{N-1} } e^{\nu_k u_k^{ \frac{N}{N-1} } } dx + o_k(1).
    \end{flalign*}
    Using $x = r_k^{ \frac{1}{1 - \frac{\beta}{N} } } y$, we obtain 
    \begin{flalign*}
    	& \int_{ \mathbb{B}_{L_k}} \left( u_k - \frac{c_k}{A} \right)^+ \frac{1}{\lambda_k} |x|^{- \beta} u_k^{ \frac{1}{N-1} } e^{\nu_k u_k^{ \frac{N}{N-1} } } dx\\
    	& = \int_{ \mathbb{B}_L} \left( c_k \psi_k (y) - \frac{c_k}{A} \right)^+ c_k^{-1} |y|^{ - \beta} \psi_k^{ \frac{1}{N-1} } e^{ \nu_k \left( \tilde{u}_k^{ \frac{N}{N-1} } - c_k^{ \frac{N}{N-1} } \right) } dy.
    \end{flalign*}
    We also get
    \begin{flalign*}
    	I_{1,k} \geq \int_{ \mathbb{B}_L} \left( \psi_k - \frac{1}{A} \right)^+ \frac{1}{|x|^{\beta}} \psi_k^{ \frac{1}{N-1} } e^{ \frac{N}{N-1} \nu_k \phi_k \left( 1+ O_k \left( \left( \psi_k -1 \right)^2 \right) \right)  } dx + o_k(1),
    \end{flalign*}
    which means 
    \begin{flalign*}
    	\underset{k \rightarrow \infty}{\lim \inf} I_{1,k} \geq \frac{A-1}{A} \int_{ \mathbb{B}_L} \frac{1}{|x|^{\beta}} e^{ \frac{N}{N-1} \alpha_N \left( 1 - \frac{\beta}{N} \right) \phi} dx.
    \end{flalign*}
    Letting $L \rightarrow 1$, we get
    \begin{flalign*}
    	\underset{k \rightarrow \infty}{\lim \inf} I_{1,k} \geq \frac{A-1}{A}.
    \end{flalign*}
    Then we get
    \begin{flalign*}
    	\underset{k \rightarrow \infty}{\lim \sup} \int_{ \mathbb{B} } \left| \nabla u_k^A \right|^N + \tau \left| u_k^A \right|^N dx \leq 1- \left( 1 - \frac{1}{A} \right) + o_k (1).
    \end{flalign*}    
    Hence, the result is completed.
\end{proof}

\begin{cor}
	For any $c>0$, we have 
	\begin{flalign*}
		\underset{k \rightarrow \infty}{\lim} \int_{ \left\lbrace u_k \leq c \right\rbrace  } \left| \nabla u_k \right|^N + \tau \left|u_k \right|^N dx =0.
	\end{flalign*}
\end{cor}

\begin{cor}
	If $u_k$ is radially symmetric and radially decreasing, then there exists a constant $r_c >0$ such that
	\begin{flalign*}
		\left\lbrace x \in \mathbb{R}^N: ~ u_k (x) \leq c \right\rbrace  = \mathbb{R}^N \setminus \mathbb{B}_{r_c}.
	\end{flalign*}
    In addition, for any $\delta >0$, we have 
    \begin{flalign*}
    	\underset{k \rightarrow \infty}{\lim} \int_{ \mathbb{B} \setminus \mathbb{B}_{\delta} } \left| \nabla u_k \right|^N + \tau \left|u_k \right|^N dx =0.
    \end{flalign*}
\end{cor}

\begin{lem}
	\begin{flalign}\label{eq: 3.2}
		\underset{k \rightarrow \infty}{\lim} \int_{\mathbb{B}} \frac{1}{|x|^{\beta}} \Psi \cdot \mu_{\beta, \delta_k } \left( u_k \right) dx & \leq \underset{L \rightarrow + \infty}{\lim} \underset{k \rightarrow \infty}{\lim} \int_{\mathbb{B}_{L_k}} \frac{1}{|x|^{\beta}} \left( e^{\nu_k u_k^{ \frac{N}{N-1} } } - 1 \right) dx \notag \\
		& \leq \underset{k \rightarrow \infty}{\lim \sup} \frac{\lambda_k}{ c_k^{ \frac{N}{N-1} } }. 
	\end{flalign}
    Also, 
    \begin{flalign*}
    	& \frac{\lambda_k}{c_k} \rightarrow \infty,\\
    	& \underset{k}{\sup} \frac{ c_k^{ \frac{N}{N-1} } }{\lambda_k} < \infty.
    \end{flalign*}
\end{lem}

\begin{proof}
	We consider the functional,
	\begin{flalign*}
		& \int_{\mathbb{B}} \frac{1}{|x|^{\beta} } \Psi \cdot \mu_{\beta, \delta_k} \left( u_k \right) dx \\
		& = \int_{\left\lbrace u_k \leq \frac{c_k}{A} \right\rbrace } \frac{1}{|x|^{\beta} } \Psi \cdot \mu_{\beta, \delta_k} \left( u_k \right) dx + \int_{\left\lbrace u_k > \frac{c_k}{A} \right\rbrace } \frac{1}{|x|^{\beta} } \Psi \cdot \mu_{\beta, \delta_k} \left( u_k \right) dx\\
		& \leq \int_{ \mathbb{B} } \frac{1}{|x|^{\beta} } \Psi \cdot \mu_{\beta, \delta_k} \left( u_k^A \right) dx + \frac{\lambda_k A^{ \frac{N}{N-1} } }{ c_k^{ \frac{N}{N-1} } } \int_{ \mathbb{B} } \frac{1}{|x|^{\beta} } \frac{ u_k^{ \frac{N}{N-1} } \Psi \cdot \mu_{\beta, \delta_k} \left( u_k \right)}{ \lambda_k } dx.
	\end{flalign*}
    Then we have
    \begin{flalign*}
    	\int_{\mathbb{B}} \frac{1}{|x|^{\beta} } \Psi \cdot \mu_{\beta, \delta_k} \left( u_k \right) dx \leq \int_{ \mathbb{B} } \frac{1}{|x|^{\beta} } \Psi \cdot \mu_{\beta, \delta_k} \left( u_k^A \right) dx + \frac{\lambda_k A^{ \frac{N}{N-1} } }{ c_k^{ \frac{N}{N-1} } }.
    \end{flalign*}
    Since $u_k$ is radial and decreasing, with Radial Lemma, there exists a positive constant $L$ such that $u_k^A = u_k \leq 1$ on $\mathbb{B} \setminus \mathbb{B}_L$. Also, for any $p>0$, there exists a constant $C(p) >0$ such that
    \begin{flalign*}
    	\int_{\mathbb{B} \setminus \mathbb{B}_L } \frac{1}{|x|^{\beta} } \Psi \cdot \mu_{\beta, \delta_k, p} \left( u_k \right) dx \leq C(p) \int_{\mathbb{B} \setminus \mathbb{B}_L } u_k^N dx = o_k (1).
    \end{flalign*}
    From classical Moser-Trudinger inequality and Lemma \eqref{lem: 3.1}, we have
    \begin{flalign*}
    	\underset{k}{ \sup } \int_{\mathbb{B}_L} \frac{1}{|x|^{\beta}} \Psi \cdot \mu_{\beta, \delta_k, p} \left( \left( u_k^A - u_k (L)\right) \right) dx < \infty,
    \end{flalign*}
    for any $p < A^{ \frac{1}{N-1} }$, where
    \begin{flalign*}
    	& \Psi \cdot \mu_{\beta, \delta_k, p} \left( u \right) = \Psi \left( p \left( \alpha_N \left( 1 - \frac{\beta}{N} \right)- \delta_k \right) |u|^{\frac{N}{N-1} } \right).
    \end{flalign*}
    It is also 
    \begin{flalign*}
    	\underset{k}{ \sup } p \nu_k \left\| \left(u_k^A - u_k (L) \right)^+ \right\|_{ W^{1,N, \tau } }^{ \frac{N}{N-1} } < \alpha_N \left( 1- \frac{\beta}{N} \right).
    \end{flalign*}
    Then 
    \begin{flalign*}
    	\underset{k}{ \sup } \int_{\mathbb{B}_L} \frac{1}{|x|^{\beta}} \Psi \cdot \mu_{\beta, \delta_k, p} \left( u_k^A \right) dx < \infty,
    \end{flalign*}
    for any $p <A$. For any constants $q$ such that $0 < q < p$, we have 
    \begin{flalign*}
    	q \left| u_k^A \right|^{ \frac{N}{N-1} } \leq p \left| \left( u_k^A - u_k (L) \right)^+ \right|^{ \frac{N}{N-1} } + C \left( q, p \right).
    \end{flalign*} 
    Then we have result that
    \begin{flalign*}
    	\underset{k \rightarrow \infty}{\lim} \int_{ \mathbb{B}_L} \frac{1}{|x|^{\beta}} \Psi \cdot \mu_{\beta, \delta_k} \left( q \left|u_k^A \right| \right) dx =0,
    \end{flalign*}
    by $u_k^A \rightarrow 0$ almost everywhere in $\mathbb{B}_L$. Hence, we have
    \begin{flalign*}
    	\underset{k \rightarrow \infty}{\lim \sup} \int_{\mathbb{B}} \frac{1}{|x|^{\beta}} \Psi \cdot \mu_{\beta, \delta_k} \left( u_k \right) dx \leq \underset{k \rightarrow \infty}{\lim \sup} \frac{\lambda_k A^{ \frac{N}{N-1} } }{ c_k^{ \frac{N}{N-1} } }.
    \end{flalign*}
    Letting $A \rightarrow 1$, then the first part of the proof is completed.
    
    Now we assume that $\{\frac{\lambda_k}{c_k}\}_k$ is bounded. Then,
    \begin{flalign*}
    	\frac{\lambda_k}{ c_k^{ \frac{N}{N-1} } } \rightarrow 0,
    \end{flalign*}
    which is impossible because of \eqref{eq: 3.2}. In addition, we have that 
    \begin{flalign*}
    	\underset{k}{\sup} \frac{ c_k^{ \frac{N}{N-1} } }{\lambda_k} < \infty.
    \end{flalign*}
    Then the second is completed.
\end{proof}

\begin{lem} \label{lem: 3.3}
	\begin{flalign*}
		\underset{k \rightarrow \infty}{\lim} \frac{1}{\lambda_k} \int_{\mathbb{B}} \eta \cdot \frac{1}{|x|^{\beta}} c_k u_k^{ \frac{1}{N-1} } \Psi^{\prime} \cdot \mu_{\beta, \delta_k} \left( u_k \right) dx = \eta (0),
	\end{flalign*}
    for any $\eta \in C_0^{\infty} \left( \mathbb{B}\right)$.
\end{lem}

\begin{proof}
	We suppose that $\text{supp} \eta \subset \mathbb{B}_{\rho}$, and $L_k := r_k^{ \frac{N}{N - \beta} } L$, then
	\begin{flalign*}
		\frac{1}{\lambda_k} \int_{\mathbb{B}} \eta \cdot \frac{1}{|x|^{\beta}} c_k u_k^{ \frac{1}{N-1} } \Psi^{\prime} \cdot \mu_{\beta, \delta_k} \left( u_k \right) dx \leq I_{1,k} + I_{2,k} + I_{3,k},
	\end{flalign*}
    where 
    \begin{flalign*}
    	& I_{1,k} : = \frac{1}{\lambda_k} \int_{ \left\lbrace u_k \geq \frac{c_k}{A} \right\rbrace \setminus \mathbb{B}_{L_k} } \eta \cdot \frac{1}{|x|^{\beta}} c_k u_k^{ \frac{1}{N-1} } \Psi^{\prime} \cdot \mu_{\beta, \delta_k} \left( u_k \right) dx,\\
    	& I_{2,k} : = \frac{1}{\lambda_k} \int_{ \mathbb{B}_{L_k} } \eta \cdot \frac{1}{|x|^{\beta}} c_k u_k^{ \frac{1}{N-1} } \Psi^{\prime} \cdot \mu_{\beta, \delta_k} \left( u_k \right) dx,\\
    	& I_{3,k} : = \frac{1}{\lambda_k} \int_{ \left\lbrace u_k < \frac{c_k}{A} \right\rbrace  } \eta \cdot \frac{1}{|x|^{\beta}} c_k u_k^{ \frac{1}{N-1} } \Psi^{\prime} \cdot \mu_{\beta, \delta_k} \left( u_k \right) dx.
    \end{flalign*}
    We only show that
    \begin{flalign*}
    	I_{1,k} = I_{3,k} = o_k (1),\\
    	I_{2,k} = \eta (0) + o_k (1).
    \end{flalign*}
   We consider the first part,
   \begin{flalign*}
   	    \left| I_{1,k} \right| & \leq \frac{1}{\lambda_k} \left\| \eta \right\|_{L^{\infty} } \int_{ \left\lbrace u_k \geq \frac{c_k}{A}  \right\rbrace \setminus \mathbb{B}_{L_k} } \frac{1}{|x|^{\beta}} c_k u_k^{ \frac{1}{N-1} } \Psi^{\prime} \cdot \mu_{\beta, \delta_k} \left( u_k \right) dx\\
   	    & \leq A \left\| \eta \right\|_{ L^{\infty} } \left( 1- \frac{1}{\lambda_k} \int_{   \left\lbrace u_k \geq \frac{c_k}{A}  \right\rbrace \cap \mathbb{B}_{L_k}  } \frac{1}{|x|^{\beta}} u_k^{ \frac{N}{N-1} } \Psi^{\prime} \cdot \mu_{\beta, \delta_k } \left( u_k \right) dx \right).
   \end{flalign*}  
    Then we have
    \begin{flalign*}
    	& \frac{1}{\lambda_k} \int_{ \left\lbrace u_k \geq \frac{c_k}{A}  \right\rbrace \cap \mathbb{B}_{L_k} } \frac{1}{|x|^{\beta}} u_k^{ \frac{N}{N-1} } \Psi^{\prime} \cdot \mu_{\beta, \delta_k} \left( u_k \right) dx \\
    	 &  = \frac{1}{ c_k^{ \frac{N}{N-1} } e^{ \nu_k c_k^{ \frac{N}{N-1} } } } \int_{ \left\lbrace \tilde{u}_k \geq \frac{c_k}{A}  \right\rbrace \cap \mathbb{B}_L } \frac{1}{|y|^{ \beta } } \tilde{u}_k^{ \frac{N}{N-1} } \Psi^{\prime} \cdot \mu_{\beta, \delta_k} \left( \tilde{u}_k \right) dy.
    \end{flalign*}
    In addtiton, from defination of $r_k^N$, $\psi_k$ and $\phi_k$, we have
    \begin{flalign*}
    	& \frac{1}{ c_k^{ \frac{N}{N-1} } e^{ \nu_k c_k^{ \frac{N}{N-1} } } } \int_{ \left\lbrace \tilde{u}_k \geq \frac{c_k}{A}  \right\rbrace \cap \mathbb{B}_L } \frac{1}{|y|^{ \beta } } \tilde{u}_k^{ \frac{N}{N-1} } \Psi^{\prime} \cdot \mu_{\beta, \delta_k} \left( \tilde{u}_k \right) dy\\
    	& = \int_{ \left\lbrace \tilde{u}_k \geq \frac{c_k}{A}  \right\rbrace \cap \mathbb{B}_L } \frac{1}{|x|^{\beta}} \psi_k^{ \frac{N}{N-1} } e^{ \frac{N}{N-1} \nu_k \phi_k \left( 1+ O_k \left( \left( \psi_k -1 \right)^2 \right) \right)  } dx + o_k(1).
    \end{flalign*}
    Letting $k \rightarrow \infty$, then 
    \begin{flalign*}
    	\left| I_{1,k} \right| \leq A \left\| \eta \right\|_{ L^{\infty} } \left( 1-  \int_{\mathbb{B}_L} \frac{1}{|x|^{\beta}} e^{ \frac{N}{N-1} \alpha_N \left( 1- \frac{\beta}{N} \right) \phi } dx \right).
    \end{flalign*}
    Therefore, making $L \rightarrow 1^-$,
    \begin{flalign*}
    	& \underset{k \rightarrow \infty}{\lim} \left| I_{1,k} \right| \leq \underset{k \rightarrow \infty}{\lim} A \left\| \eta \right\|_{ L^{\infty} } \left( 1-  \int_{\mathbb{B}_L} \frac{1}{|x|^{\beta}} e^{ \frac{N}{N-1} \alpha_N \left( 1- \frac{\beta}{N} \right) \phi } dx \right) =0.
    \end{flalign*} 
    Using Lemma \eqref{lem: 3.1} and \eqref{eq: 3.2}, we have
    \begin{flalign*}
    	I_{2,k} & = \frac{1}{\lambda_k} \int_{ \mathbb{B}_{L_k} } \eta \cdot \frac{1}{|x|^{\beta}} c_k u_k^{ \frac{1}{N-1} } \Psi^{\prime} \cdot \mu_{\beta, \delta_k} \left( u_k \right) dx\\
    	& = \eta (0) \int_{\mathbb{B}_L} \frac{1}{|x|^{\beta}} e^{ \frac{N}{N-1} \alpha_N \left( 1- \frac{\beta}{N} \right) \phi } dx + o_k (1),
    \end{flalign*}
    where $o_k (1) \rightarrow 0$ as $k \rightarrow \infty$. 
    
    Finally, we consider the third part, then 
    \begin{flalign*}
    	I_{3,k} & = \frac{1}{\lambda_k} \int_{ \left\lbrace u_k < \frac{c_k}{A} \right\rbrace  } \eta \cdot \frac{1}{|x|^{\beta}} c_k u_k^{ \frac{1}{N-1} } \Psi^{\prime} \cdot \mu_{\beta, \delta_k} \left( u_k \right) dx\\
    	& \leq  \frac{c_k}{\lambda_k} \left\| \eta \right\|_{ L^{\infty} } \int_{ \left\lbrace u_k < \frac{c_k}{A} \right\rbrace } \frac{1}{|x|^{\beta}} \left|u_k^A \right|^{ \frac{1}{N-1} } \Psi^{\prime} \cdot \mu_{\beta, \delta_k} \left( u_k \right) dx.
    \end{flalign*}
    Also, with H\"{o}lder inequality, we have
    \begin{flalign*}
    	& \int_{ \left\lbrace u_k < \frac{c_k}{A} \right\rbrace } \frac{1}{|x|^{\beta}} \left|u_k^A \right|^{ \frac{1}{N-1} } \Psi^{\prime} \cdot \mu_{\beta, \delta_k} \left( u_k \right) dx \leq C (N) < \infty,
    \end{flalign*}
    for any $0<p < A$. Then,
    \begin{flalign*}
    	\left| I_{3,k} \right| \leq C (N) \frac{c_k}{\lambda_k} \left\| \eta \right\|_{ L^{\infty} } \rightarrow 0,
    \end{flalign*}
    as $k \rightarrow \infty$. Then the second part of the proof is completed.
\end{proof}

\begin{lem}
	For any $R>0$ and $1< p<N$, we have 
	\begin{flalign*}
		\begin{cases}
			& c_k^{ \frac{1}{N-1} } u_k \rightharpoonup G, ~ W^{1,p } \left( \mathbb{B} \right),\\
			& c_k^{ \frac{1}{N-1} } u_k \rightarrow G, ~ L^s \left( \mathbb{B} \right), ~ 1 < s < \frac{Np }{N-p},
		\end{cases}
	\end{flalign*}
    where $G$ satisfies the following equation in distributional sense,
    \begin{flalign*}
    	- \operatorname{div} \left( \left| \nabla G\right|^{N -2} \nabla G  \right) + \tau G^{N-1} = \delta_0.
    \end{flalign*}
    In addition, 
    \begin{flalign*}
    	c_k^{ \frac{1}{N-1} } u_k \rightarrow G,
    \end{flalign*}
    in $C_{loc}^{1,\theta} \left( \overline{\mathbb{B}} \setminus \{0\} \right)$, $ 0 < \theta < 1$.
\end{lem}

\begin{proof}
	Setting $U_k = c_k^{ \frac{1}{N-1} } u_k$ and Euler-Lagrange equation, we have 
	\begin{flalign*}
		-\operatorname{div} \left( \left| \nabla U_k \right|^{N-2} \nabla U_k \right) + \tau U_k^{N-1} = \frac{c_k}{\lambda_k} u_k^{ \frac{1}{N-1} } |x|^{- \beta} \Psi^{\prime} \cdot \mu_{\beta,\delta_k} \left( u_k \right).
	\end{flalign*}
    \textbf{Part I}. For any $0<R< \frac{1}{2} $ and $1 < p< N$, we have
    \begin{flalign*}
    	\int_{ \mathbb{B}_R } \left| \nabla U_k \right|^p + \tau \left| U_k \right|^p dx \leq C \left( p, R\right).
    \end{flalign*}
    We also denote 
    \begin{flalign*}
    	& \Omega_t := \left\lbrace x \in \mathbb{B}: ~ 0 \leq U_k \leq t \right\rbrace ,\\
    	& U_k^t := \min \left\lbrace U_k,t \right\rbrace \in W_0^{1,N} \left( \mathbb{B} \right). 
    \end{flalign*}
    Then we have
    \begin{flalign*}
    	\int_{ \Omega_t}  \left| \nabla U_k^t \right|^N + \tau \left| U_k^t \right|^N dx & \leq \int_{ \mathbb{B} } U_k^t \cdot \frac{1}{\lambda_k} |x|^{- \beta} c_k u_k^{ \frac{1}{N-1} } \Psi^{\prime} \cdot \mu_{\beta, \delta_k} \left( u_k \right) dx \\
    	& \leq C t.
    \end{flalign*}
    Let $\eta \in C_0^{\infty} \left( \mathbb{B} \right)$ be a radially symmetric cut-off function such that
    \begin{flalign*}
    	\eta (x) = 
    	\begin{cases}
    		& 1, ~ \mathbb{B}_R,\\
    		& 0, ~ \mathbb{B} \setminus \mathbb{B}_{2R}.
    	\end{cases}
    \end{flalign*}
    We let $t$ large enough such that $\mathbb{B} \setminus \Omega_t \subset \mathbb{B}_R$. There exists a positive constant $C_1(R) >0$ such that
    \begin{flalign*}
    	\int_{ \mathbb{B}_{2R} } \left| \nabla \left( \eta U_k^t \right) \right|^N dx \leq  C_1 (R) t.
    \end{flalign*}
    There exists a constant $\rho_k >0$ such that $U_k \left( \rho_k \right) = t$. Then we have
    \begin{flalign} \label{eq: 3.3}
    	\inf \left\lbrace \int_{ \mathbb{B}_{2R} } \left| \nabla u \right|^N dx, ~ u \in W_0^{1,N} \left( \mathbb{B}_{2R} \right), ~ u \lvert_{\rho_k} =t \right\rbrace \leq C_1 (R) t.
    \end{flalign}
    M. Struwe proved that this inﬁmum is attained by the function
    \begin{flalign*}
    	V_k (x) & =
    	\begin{cases}
    		& \frac{-t \ln \left( \frac{|x|}{2R} \right) }{ \ln \left( \frac{2R}{ \rho_k } \right) },~ \mathbb{B}_{2R} \setminus \mathbb{B}_{ \rho_k },\\
    		& t, ~ \mathbb{B}_{ \rho_k }.
    	\end{cases}
    \end{flalign*}
    in \cite{8}. From $\left\| \nabla V_k \right\|_{ L^N \left( \mathbb{B}_{2R} \right) }^N$ and  the estimate of \eqref{eq: 3.3}, we have
    \begin{flalign*}
    	\rho_k \leq 2R e^{ - C_1 \left( t \right) }, ~ C_1 >0.
    \end{flalign*}
    Then we have
    \begin{flalign*}
    	\left| \left\lbrace x \in \mathbb{B}_{2R}: ~ U_k \geq t \right\rbrace  \right| := \left| \mathbb{B}_{\rho_k} \right| \leq \frac{\omega_{N-1}}{N} 2^N R^N e^{ - C_2 (R)t },
    \end{flalign*}
    where $C_2 \left(R \right)$ is a positive constant depending only on $R$.
    Let $m \in \mathbb{N}^+$ such that $t \leq m$, then for any $\delta < C_1(R)$, 
    \begin{flalign*}
    	\int_{\mathbb{B}_R} e^{ \delta U_k} dx & \leq \sum_{j=0}^{\infty} \left| \left\lbrace  j \leq U_k \leq m+1 \right\rbrace  \right| e^{ \delta \left( j+1 \right)} \\
    	& \leq e^{\delta m} \left| \mathbb{B}_R \right| + C_1(R) \sum_{j=m+1}^{\infty} e^{ - \left(C_2(R) - \delta \right) m } e^{\delta} \leq C (R).
    \end{flalign*}
    We consider the Euler-Lagrange equation with the test function,
    \begin{flalign*}
    	\phi (x) = \ln \frac{ 1+ 2 \left( U_k (x) - U_k(R) \right)^+}{ 1+ \left( U_k (x) - U_k(R) \right)^+ }.
    \end{flalign*}
   We have 
   \begin{flalign*}
   	    & \int_{\mathbb{B}_R} - \phi \cdot \operatorname{div} \left( \left| \nabla U_k \right|^{N-2} \nabla U_k \right) dx + \int_{\mathbb{B}_R} \phi \cdot U_k^{N-1} dx \\
   	    & = \frac{c_k}{\lambda_k} \int_{\mathbb{B}_R} \phi \cdot |x|^{- \beta} u_k^{ \frac{1}{N-1} } \Psi^{\prime} \cdot \mu_{\beta, \delta_k} \left( u_k \right) dx.
   \end{flalign*}
    \begin{flalign*}
    	&\int_{\mathbb{B}_R} \frac{\left| \nabla U_k \right|^N}{ \left( 1+ U_k(x) - U_k(R)  \right)\left( 1+ 2 \left(U_k(x) - U_k(R) \right) \right)  } dx\\
    	& \leq \ln 2 \int_{\mathbb{B}_R} \frac{1}{\lambda_k} |x|^{ -\beta } c_k u_k^{ \frac{1}{N-1} } \Psi^{\prime} \cdot \mu_{\beta, \delta_k } \left( u_k \right) dx - \tau \int_{ \mathbb{B}_R } \phi \cdot U_k^{N-1} dx\\
    	& \leq C.
    \end{flalign*}
    For any $1< p< N$, with the Young's inequality, we have
    \begin{flalign*}
    	& \left\| \nabla U_k \right\|_{L^p}^p \leq \int_{\mathbb{B}_R} \frac{\left| \nabla U_k \right|^N}{ \left( 1+ U_k(x) - U_k(R)  \right)\left( 1+ 2 \left(U_k(x) - U_k(R) \right) \right)  } dx\\
    	& + \int_{\mathbb{B}_R} \left( \left( 1+ U_k \right) \left( 1+ 2U_k \right) \right)^{ \frac{p}{N-p} }dx
    \end{flalign*}
    \begin{flalign*}
    	& \leq \int_{\mathbb{B}_R} \left\lbrace \frac{\left| \nabla U_k \right|^N}{ \left( 1+ U_k(x) - U_k(R)  \right)\left( 1+ 2 \left(U_k(x) - U_k(R) \right) \right)  } + C e^{ \delta U_k} \right\rbrace dx.
    \end{flalign*}
    Then we have
    \begin{flalign*}
    	\int_{\mathbb{B}_R} \left| \nabla U_k \right|^p dx \leq C \left( p, R \right).
    \end{flalign*}

    \textbf{Part II}. $\{U_k\}_k$ is bounded in $L^1 \left( \mathbb{B}_R \right)$. \\
    We suppose that 
    \begin{flalign*}
	    \left\| U_k \right\|_{L^1} \rightarrow \infty,
    \end{flalign*}
    as $k \rightarrow \infty$. We also set
    \begin{flalign*}
    	W_k (x) := \frac{U_k}{\left\| U_k \right\|_{L^1}},
    \end{flalign*}
    and,
    \begin{flalign*}
    	& - \operatorname{div} \left( \left| \nabla W_k \right|^{N-2} \nabla W_k \right) + \tau W_k^{N-1} = \frac{1}{\left\| u_k \right\|_{L^1}^{N-1} } \frac{1}{\lambda_k} u_k^{ \frac{1}{N-1} } |x|^{- \beta} \Psi^{\prime} \cdot \mu_{\beta, \delta_k} \left( u_k \right).
    \end{flalign*}
    From Lemma \eqref{lem: 3.3}, for $k>0$ sufficiently large and $1< p <N$, we have
    \begin{flalign*}
    	\operatorname{div} \left( \left| \nabla W_k \right|^{N-2} \nabla W_k \right)  \in L^1 \left( \mathbb{B}_{R} \right),
    \end{flalign*}
    and 
    \begin{flalign*}
    	\int_{\mathbb{B}_R} \left| \nabla W_k \right|^p dx \leq C \left( R, p\right).
    \end{flalign*}
    Together with Gagliardo–Nirenberg inequality, we can find $\theta (p) \in (0,1)$ such that
    \begin{flalign*}
    	\left\| W_k \right\|_{L^p} \leq C(p,R) \left\| W_k \right\|_{L^1}^{\theta(p) } \left\| \nabla W_k \right\|_{L^p}^{1- \theta(p)} \leq C(p, R).
    \end{flalign*}
    Then we have, $\{W_k\}_k$ is bounded in $W^{1,p} \left( \mathbb{B}_R \right)$, and up to a subsequence,  
    \begin{flalign*}
    	& W_k \rightharpoonup W, ~W^{1,p} \left( \mathbb{B}_R \right),\\
    	& W_k \rightarrow W, ~ L^1 \left( \mathbb{B}_R \right).
    \end{flalign*}
    From the equation and the and the Dirac measure, we have 
    \begin{flalign*}
    	\int_{\mathbb{B}_R} \left| \nabla W_k \right|^{N-2} \nabla W_k \nabla \phi dx \rightarrow \int_{\mathbb{B}_R} \left| \nabla W \right|^{N-2} \nabla W \nabla \phi dx, ~ \forall \phi \in W^{1,p} \left( \mathbb{B}_R \right). 
    \end{flalign*}
    Then we have
    \begin{flalign} \label{eq: 3.4}
    	\int_{\mathbb{B}_R} \left\lbrace  \left| \nabla W \right|^{N-2} \nabla W \nabla \phi + W^{N-1} \phi \right\rbrace dx=0, ~ \forall \phi \in W^{1,p} \left( \mathbb{B}_R \right).
    \end{flalign}
    From \eqref{eq: 3.4}, we have $W=0$, which contradicts with $\left\| W \right\|_{L^1} =1$. Then the sequence $\{U_k\}_k$ is bounded in $L^1$. In addition, we have 
    \begin{flalign*}
    	\int_{\mathbb{B}_R} \left|U_k \right|^p dx \leq C \left( p, R \right),
    \end{flalign*}
    which means that $\{U_k\}_k$ is bounded in $W^{1,p} \left( \mathbb{B}_R \right)$. Hence, the second part is completed; i.e.
    \begin{flalign*}
    	U_k \rightharpoonup G, ~ 1< p< N,  ~ \forall R>0,~ W^{1,p} \left( \mathbb{B}_R \right).
    \end{flalign*}

    \textbf{Part III}. $G \in C^{1, \alpha}_{loc} \left( \overline{\mathbb{B}} \setminus \{0\} \right)$.\\
    There holds
    \begin{flalign*}
    	&\int_{\mathbb{B}_R} \left| \nabla U_k \right|^{N-2} \nabla U_k \nabla \phi dx + \tau \int_{\mathbb{B}_R} U_k^{N-1} \phi dx \\
    	& = \frac{1}{\lambda_k} \int_{\mathbb{B}_R} \phi \cdot \frac{1}{|x|^{\beta}} c_k u_k^{ \frac{1}{N-1} } \Psi^{\prime} \cdot \mu_{\beta, \delta_k} \left( u_k \right) dx ,
    \end{flalign*}
    for any $\phi \in C_0^{\infty} \left( \mathbb{B} \right)$. Letting $k \rightarrow \infty$ and Lemma \eqref{lem: 3.3}, then we have $\int_{\mathbb{B}_R} \left\lbrace \left| \nabla G \right|^{N-2} \nabla G \nabla \phi + \tau G^{N-1} \phi \right\rbrace  dx = \phi (0)$.
    Hence $G$ satisﬁes the following equation in a distributional sense,
    \begin{flalign*}
    	- \operatorname{div} \left( \left| \nabla G \right|^{N-2} \nabla G \right) + \tau G^{N-1} = \delta_0.
    \end{flalign*}
    From the Lemma 3.10 of \cite{3}, we have that there exists cpnstant $0<\alpha<1$ such that
    \begin{flalign*}
    	G \in C^{1, \alpha}_{loc} \left( \overline{ \mathbb{B} } \setminus \{0\} \right). 
    \end{flalign*}
\end{proof}

\begin{lem}
	\begin{flalign*}
		\underset{k \rightarrow \infty}{\lim} \int_{\mathbb{B}} \frac{1}{|x|^{\beta}} \Psi \cdot \mu_{\beta,0} \left( u_k \right) dx \leq \frac{\omega_{N-1}}{N- \beta} \exp \left\lbrace \alpha_N \left( 1 - \frac{\beta}{N} \right) A_0 + \sum_{j=0}^{N-1} \frac{1}{j} \right\rbrace .
 	\end{flalign*}
\end{lem}

\begin{proof}
	From \cite{13} and \cite{28}, we have
	\begin{flalign*}
		G (x) = - \frac{N}{ \alpha_N } \ln \left| x \right| + A_0 + O \left( |x|^N \ln^N |x| \right),
	\end{flalign*}
    where $A_0$ is a constant depending only on the point $0$, and $  O \left( |x|^N \ln^N |x| \right) \in C^1_{loc} \left( \overline{ \mathbb{B} } \setminus \{0\} \right)$.
    We only show 
    \begin{flalign*}
    	\underset{k \rightarrow \infty}{\lim} \int_{ \mathbb{B} \setminus \mathbb{B}_{\delta} } \left| \nabla c_k^{ \frac{1}{N-1} } u_k \right|^{N} + \tau \left| c_k^{ \frac{1}{N-1} } u_k \right|^N dx & = \int_{ \mathbb{B} \setminus \mathbb{B}_{\delta} } \left| \nabla G \right|^{N} + \tau \left| G \right|^N dx\\
    	&= \int_{ \mathbb{B} \setminus \mathbb{B}_{\delta} }  G \left| \nabla G \right|^{N-2} \frac{\partial G}{ \partial \mathbf{n} } dS\\
    	& = G \left( \delta \right) \left| G^{\prime } \left( \delta \right) \right|^{N-1} \delta^{N-1} \omega_{N-1}.
    \end{flalign*}
    Then we have 
    \begin{flalign*}
    	\int_{ \mathbb{B}_{\delta} } \left| \nabla u_k \right|^N + \tau \left|u_k \right|^N dx = \frac{1}{ c_k^{ \frac{N}{N-1} } } \left( - \frac{N}{ \alpha_N \left( 1 - \frac{\beta}{N} \right) } \ln \delta + A_0 + O \left( \delta^N \ln^N \delta \right) + o_k (1) \right).
    \end{flalign*}
    Let
    \begin{flalign*}
    	s_k & := \int_{ \mathbb{B}_{\delta} } \left| \nabla u_k \right|^N dx = 1 - \int_{ \mathbb{B} \setminus \mathbb{B}_{\delta} } \left| \nabla u_k \right|^N  + \tau \left| u_k \right|^N dx - \tau \int_{ \mathbb{B}_{\delta} } \left| u_k \right|^N dx\\
    	& = 1 - \frac{1}{ c_k^{ \frac{N}{N-1} } } \left( - \frac{N}{ \alpha_N \left( 1 - \frac{\beta}{N} \right) } \ln \delta + A_0 + O \left( \delta^N \ln \delta \right) + o_k (1) \right) + o_k (1).
    \end{flalign*}
    Letting $w_k (x):= \left( u_k - u_k (\delta) \right)^+$, it is obvious that $w_k \in W_0^{1,N} \left( \mathbb{B}_{\delta} \right)$ and $w_k \rightharpoonup 0$ in $W_0^{1,N} \left( \mathbb{B}_{\delta} \right)$. From Lemma 3.11 of \cite{25}, we have
    \begin{flalign*}
    	& \underset{k \rightarrow \infty}{\lim \sup} \int_{ \mathbb{B}_{\delta} } \frac{1}{|x|^{\beta}} \left\lbrace  \exp \left\lbrace  \alpha_N \left( 1 - \frac{\beta}{N} \right) \left( \frac{w_k}{s_k^{ \frac{1}{N} } } \right)^{ \frac{N}{N-1} } \right\rbrace  -1 \right\rbrace dx\\
    	& \leq \delta^N \frac{\omega_{N-1}}{N - \beta}e^{ \sum_{j=1}^{N-1} \frac{1}{j} }.
    \end{flalign*}
    Note that 
    \begin{flalign*}
    	\nu_k u_k^{ \frac{N}{N-1} } \leq \alpha_N\left(1 - \frac{\beta}{N} \right) \left| \frac{w_k}{ s_k^{ \frac{1}{N} } } \right|^{ \frac{N}{N-1} } - N \ln \delta + \alpha_N \left( 1 - \frac{\beta}{N} \right) A_0 + o_{\delta} (1) + o_k \left( L \right).
    \end{flalign*}
    \begin{flalign*}
    	\alpha_N\left( 1 - \frac{\beta}{N} \right) w_k^{ \frac{N}{N-1} } & \leq \left| \frac{w_k}{ s_k^{ \frac{1}{N} } } \right|^{ \frac{N}{N-1} }\\
    	& - \frac{1}{N-1} \left( - \frac{N}{ \alpha_N \left( 1 - \frac{\beta}{N} \right) } \ln \delta + A_0 + o_{\delta} (1) + o_k \left( L \right) \right).
    \end{flalign*}
    In addition, we have
    \begin{flalign*}
    	u_k \left( \delta \right) w_k^{ \frac{1}{N-1} } = - \frac{N}{ \alpha_N\left( 1 - \frac{\beta}{N} \right) } \ln \delta + A_0 + o_{\delta} (1) + o_k \left( L \right).
    \end{flalign*}
    From above, we have
    \begin{flalign*}
    	& \int_{\mathbb{B}_{L_k}} \frac{1}{|x|^{\beta}} e^{ \alpha_N \left( 1- \frac{\beta}{N} \right) u_k^{ \frac{N}{N-1} } } dx\\
    	& \leq \delta^{-N} e^{ \nu_k A_0 + o_{\delta} (1) +o_k(L) } \int_{\mathbb{B}_{L_k}} \frac{1}{|x|^{\beta}} \exp \left\lbrace \nu_k \left( \frac{w_k}{s_k^{ \frac{1}{N} } } \right)^{ \frac{N}{N-1} } \right\rbrace dx \\
        & \leq \delta^{-N} e^{ \nu_k A_0 } \int_{\mathbb{B}_{L_k}} \frac{1}{|x|^{\beta}} \left\lbrace  \exp \left\lbrace \nu_k \left( \frac{w_k}{s_k^{ \frac{1}{N} } } \right)^{ \frac{N}{N-1} } \right\rbrace -1 \right\rbrace  dx.
    \end{flalign*}
    Then
    \begin{flalign*}
    	\underset{k \rightarrow \infty}{\lim \sup}\int_{\mathbb{B}_{L_k}} \frac{1}{|x|^{\beta}} e^{ \nu_k u_k^{ \frac{N}{N-1} } } dx \leq \frac{\omega_{N-1}}{N - \beta} \exp \left\lbrace \alpha_N \left( 1-\frac{\beta}{N} \right) A_0 + \sum_{j=1}^{N-1} \frac{1}{j} \right\rbrace .
    \end{flalign*}
    There exists $N \in \mathbb{N}^+$ such that $\left\lbrace x\ \in \mathbb{R}^N, ~ u_k \geq \frac{c_k}{A} \right\rbrace \subset \mathbb{B}_{L_k}$, then we have
    \begin{flalign*}
    	\underset{k \rightarrow \infty}{\lim \sup} \int_{\mathbb{B}_{\delta} \setminus \mathbb{B}_{L_k} } \frac{1}{|x|^{\beta} } \Psi \cdot \mu_{\beta, \delta_k} \left( u_k \right) dx &= \underset{k \rightarrow \infty}{\lim \sup} \int_{\mathbb{B}_{\delta} \setminus \mathbb{B}_{L_k} } \frac{1}{|x|^{\beta} } \Psi \cdot \mu_{\beta, \delta_k} \left( u_k^A \right) dx\\
    	& = 0.
    \end{flalign*}
    On the other hand, from radial Lemma, there exists a constant $C = C \left( \delta \right)>0$ such that
    \begin{flalign*}
    	\int_{ \mathbb{B} \setminus \mathbb{B}_{\delta} } \frac{1}{|x|^{\beta}} \Psi \cdot \mu_{\beta, \delta_k } \left( u_k \right) dx \leq C \left\| u_k \right\|_{L^N}^N.
    \end{flalign*}
    Since $\left\| u_k \right\|_{L^N}^N \rightarrow 0$, then we have
    \begin{flalign*}
    	\int_{ \mathbb{B} \setminus \mathbb{B}_{\delta} } \frac{1}{|x|^{\beta}} \Psi \cdot \mu_{\beta, \delta_k} \left( u_k \right) dx \rightarrow 0,
    \end{flalign*}
    as $k \rightarrow \infty$. In addition, we have
    \begin{flalign*}
    	\int_{\mathbb{B}} \frac{1}{|x|^{\beta}} \Psi \cdot \mu_{\beta, \delta_k} \left( u_k \right) dx & = \left\lbrace \int_{\mathbb{B}_{L_k}} 
    	+ \int_{\mathbb{B}_{\delta} \setminus \mathbb{B}_{L_k}} + \int_{\mathbb{B} \setminus \mathbb{B}_{\delta} } \right\rbrace  \frac{1}{|x|^{\beta}} \Psi \cdot \mu_{\beta, \delta_k} \left( u_k \right) dx .
    \end{flalign*}
    Then the proof is completed.
\end{proof}

\begin{lem}
	There exists  a sequence $\left\lbrace  u_k^{\prime} \right\rbrace_k \subset W_0^{1,N} \left( \mathbb{B} \right)$ with $ \left\|u_k^{\prime} \right\|_{ W^{1,N, \tau} } =1$ such that
	\begin{flalign*}
		\int_{\mathbb{B}} \frac{1}{|x|^{\beta}} \Psi \cdot \mu_{\beta,0} \left( u_k^{\prime} \right) dx > \frac{\omega_{N-1} }{N- \beta} \exp \left\lbrace \alpha_N \left( 1- \frac{\beta}{N} \right) A_0 + \sum_{j=0}^{N-1} \frac{1}{j} \right\rbrace .
	\end{flalign*}
\end{lem}

\begin{proof}
	For any small enough $\epsilon >0$, we define the function,
	\begin{flalign*}
		v_{\epsilon} =
		\begin{cases}
			& C + C^{ - \frac{1}{N-1} } \left( - \frac{N-1}{ \alpha_N \left( 1-\frac{\beta}{N} \right) } \ln \left(1+ c_N \left( \frac{|x|}{\epsilon} \right)^{ \frac{N-\beta}{N-1} } \right)  + B\right), ~ |x| \leq L \epsilon;\\
			& \frac{G \left( \left| x \right| \right)}{C^{ \frac{1}{N-1} } }, ~ |x| > L \epsilon ;
		\end{cases}
	\end{flalign*}
    where $c_N = \frac{\alpha_N}{ N^{ \frac{N}{N-1} } \left( 1- \frac{\beta}{N} \right)^{ \frac{1}{1-N} } }$, and $L= \left( - \ln \epsilon \right)^{ \frac{N}{N-\beta} }$, $C$ and $B$ are functions about $\epsilon$, which are 
    \begin{flalign*}
    	& C \rightarrow \infty, ~ B \rightarrow \infty, ~ L \epsilon \rightarrow 0,
    \end{flalign*}
    as $\epsilon \rightarrow 0$. To ensure $v_{\epsilon} \in W_0^{1,N} \left( \mathbb{B} \right)$, we set
    \begin{flalign*}
    	C + C^{ - \frac{1}{N-1} } \left( - \frac{N-1}{ \alpha_N \left( 1-\frac{\beta}{N} \right) } \ln \left(1+ c_N L^{ \frac{N-\beta}{N-1} } \right)  + B\right)= \frac{G \left( \left| L \epsilon \right| \right)}{C^{ \frac{1}{N-1} } }.
    \end{flalign*}
    Then we have
    \begin{flalign*}
    	G \left( \left| L \epsilon \right| \right) & = C^{ \frac{N}{N-1} } - \frac{N-1}{ \alpha_N \left( 1- \frac{\beta}{N} \right) } \ln \left( 1 + c_N L^{ \frac{N-\beta}{N-1} } \right) +B.
    \end{flalign*}
    Thus,
    \begin{flalign*}
    	& \int_{ \mathbb{B} \setminus \mathbb{B}_{L \epsilon} } \left| \nabla u_{\epsilon} \right|^N + \tau \left| u_k \right|^N dx = \frac{1}{C^{ \frac{N}{N-1} } } \int_{ \mathbb{B} \setminus \mathbb{B}_{L \epsilon} } \left| \nabla G \right|^N + \tau \left| G \right|^N dx\\
    	& = C^{ - \frac{N}{N-1} } \left\lbrace G \left( \left| L \epsilon \right| \right) \left(1 - \tau \int_{\mathbb{B}_{L \epsilon } } G^{N-1} dx \right) \right\rbrace .
    \end{flalign*}
    By a stand calculation, we have
    \begin{flalign*}
    	\int_{ \mathbb{B}_{L \epsilon} } \left| \nabla v_{\epsilon} \right|^N dx = \omega_{N-1} \frac{ \left( -1 \right)^N N^N }{ C^{ \frac{N}{N-1} } \alpha_N^N } \frac{1}{b} \left\lbrace \ln \left( 1+ c_N L^{ \frac{1}{b} } \right) - \sum_{j=1}^{N-1} \frac{1}{j} + O \left(L^{ - \frac{1}{b} } \right) \right\rbrace .
    \end{flalign*}
    Also, it is easy to check that
    \begin{flalign*}
    	\int_{\mathbb{B}_{L \epsilon}} \left| v_{\epsilon} \right|^N dx = O \left( \left( L \epsilon \right)^N C^N \right),
    \end{flalign*}
    where $b = \frac{N- \beta}{N-1}$. On the other hand, we have
    \begin{flalign*}
    	& \int_{\mathbb{B}} \left| \nabla v_{\epsilon} \right|^N + \tau \left| v_{\epsilon} \right|^N dx = \int_{ \mathbb{B} \setminus \mathbb{B}_{L \epsilon} } + \int_{ \mathbb{B}_{L \epsilon} }\\
    	& = C^{ - \frac{N}{N-1} } \left\lbrace - \frac{N}{\alpha_N} \ln \left| L \epsilon \right| + A_0 + O \left( \left( L \epsilon \right)^N \ln  \right) \right\rbrace \\
    	& + \frac{ N^N }{ C^{ \frac{N}{N-1} } \alpha_N^N } \frac{ \omega_{N-1} }{b} \left\lbrace \ln \left( 1+ c_N L^{ \frac{1}{b} } \right) - \sum_{j=1}^{N-1} \frac{1}{j} + O \left(L^{ - \frac{1}{b} } \right) \right\rbrace +  O \left( \left( L \epsilon \right)^N C^N \right).
    \end{flalign*}
    With $\left( 1-t \right)^{ \frac{N}{N-1} } \geq 1- \frac{N}{N-1} t$, $|t| \leq 1$, we have 
    \begin{flalign*}
    	& \alpha_N \left( 1- \frac{\beta}{N} \right) v_{\epsilon}^{ \frac{N}{N-1} } \\
    	& \geq \nu_0 C^{ \frac{N}{N-1} } \left\lbrace 1 + C^{ - \frac{N}{N-1} } \left( - \frac{N-1}{ \alpha_N \left( 1-\frac{\beta}{N} \right) } \ln \left(1+ c_N \left( \frac{|x|}{\epsilon} \right)^{ \frac{N-\beta}{N-1} } \right)  + B\right) \right\rbrace^{ \frac{N}{N-1} }\\
    	& \geq \nu_0 C^{ \frac{N}{N-1} } - N \ln \left(1+ c_N \left( \frac{|x|}{\epsilon} \right)^{ \frac{N-\beta}{N-1} } \right)  + \frac{N}{N-1} \nu_0  B .
    \end{flalign*}
    Setting $\left\| v_{\epsilon} \right\|_{ W^{1,N, \tau} }^N =1$, we obtain
    \begin{flalign*}
    	C^{ \frac{N}{N-1} } = \frac{1}{ \alpha_N \left( 1- \frac{\beta}{N} \right) } \ln \frac{\omega_{N-1}}{ N \left( 1- \frac{\beta}{N}\right) } +A_0 - B - \frac{N}{\alpha_N} \ln \epsilon + O \left( R^{ - \frac{N-\beta}{N-1} } \right).
    \end{flalign*}
    From
    \begin{flalign*}
    	C^{ \frac{N}{N-1} }
    	& = \left\lbrace - \frac{N}{\alpha_N} \ln \left| L \epsilon \right| + A_0 + O \left( \left(L \epsilon \right)^N \ln^N \left(L \epsilon \right) \right) \right\rbrace \\
    	& + \frac{ N^N }{ \alpha_N^N } \frac{ \omega_{N-1} }{b} \left\lbrace \ln \left( 1+ c_N L^{ \frac{1}{b} } \right) - \sum_{j=1}^{N-1} \frac{1}{j} + O \left(L^{ - \frac{1}{b} } \right) \right\rbrace,
    \end{flalign*}
    we have 
    \begin{flalign*}
    	B & = - C^{\frac{N}{N-1}} -\frac{1}{\alpha_N \left( 1-\frac{\beta}{N} \right) } \ln \frac{\omega_{N-1}}{N \left( 1- \frac{\beta}{N} \right)} - A_0 + \frac{N}{\alpha_N} \ln \epsilon + O \left( R^{ - \frac{N-\beta}{N-1} } \right)\\
    	&= \frac{N-1}{\alpha_N \left( 1- \frac{\beta}{N}  \right) } \sum_{j=1}^{N-1} \frac{1}{j} + O \left( L^{ - \frac{N-\beta}{N-1} } \right) + O \left( \left( L \epsilon \right)^N \ln^N \left( L \epsilon \right) \right).
    \end{flalign*}
    Denote that $B_{\epsilon} =  - \frac{N-1}{ \alpha_N \left( 1-\frac{\beta}{N} \right) } \ln \left(1+ c_N \left( \frac{|x|}{\epsilon} \right)^{ \frac{N-\beta}{N-1} } \right) + B$, and Talor's fomular, then for any $\mathbb{B}_{L \epsilon}$.
    \begin{flalign*}
    	& \alpha_N \left( 1- \frac{\beta}{N} \right) v_{\epsilon}^{ \frac{N}{N-1} } \geq \alpha_N\left( 1 - \frac{\beta}{N} \right) C^{ \frac{N}{N-1} } \left(1 + C^{ - \frac{N}{N-1} } B_{\epsilon} \right)^{ \frac{N}{N-1} }\\
    	& \geq \ln \frac{\omega_{N-1}}{ N \left( 1- \frac{\beta}{N}\right) } + \alpha_N \left( 1- \frac{\beta}{N} \right) \left\lbrace A_0 + \frac{1}{N-1} B - \frac{N}{\alpha_N} \ln \epsilon + O \left( R^{ - \frac{N-\beta}{N-1} } \right) \right\rbrace \\
    	& - N \ln \left(1+ c_N \left( \frac{|x|}{\epsilon} \right)^{ \frac{N-\beta}{N-1} } \right) .
    \end{flalign*}
    Then,
    \begin{flalign*}
    	& \int_{\mathbb{B}_{L \epsilon} } \frac{1}{|x|^{\beta}} \Psi \cdot \mu_{\beta, 0} \left( v_{\epsilon} \right) dx = \int_{\mathbb{B}_{L \epsilon} } \frac{1}{|x|^{\beta}} e^{ \alpha_N \left( 1- \frac{\beta}{N} \right) v_{\epsilon}^{ \frac{N}{N-1} }  } dx + O \left( C^{N} \left| L \epsilon \right|^{ N - \beta}\right) 
    \end{flalign*}
    \begin{flalign*}
    	& \geq \exp \left\lbrace  \ln \left( \frac{ \omega_{N-1} }{ N - \beta } \right) + \alpha_N \left( 1 - \frac{\beta}{N} \right) A_0 - \left( N - \beta \right) \ln \epsilon + O\left( L^{ - \frac{N - \beta}{N-1} } \right) \right\rbrace \times\\
    	& \exp \left\lbrace \alpha_N \left( 1 - \frac{\beta}{N} \right) \frac{1}{N-1} B \right\rbrace \\
    	& \geq \frac{\omega_{N-1}}{N- \beta} e^{ \alpha_N \left( 1 - \frac{\beta}{N} \right) A_0 + \sum_{j=1}^{N-1} \frac{1}{j} } + O \left( L^{ - \frac{n - \beta}{N-1} } \right).
    \end{flalign*}
    \begin{flalign*}
    	&\int_{ \mathbb{B} \setminus \mathbb{B}_{L \epsilon} } \frac{1}{|x|^{\beta}} \Psi \cdot \mu_{\beta, 0} \left( v_{\epsilon} \right) dx \geq C \left( N, \beta \right) \int_{ \mathbb{B} \setminus \mathbb{B}_{L \epsilon} } \frac{1}{|x|^{\beta}} \left| v_{\epsilon} \right|^{ \frac{N^2}{N-1} } dx\\
    	& = \frac{ C \left( N, \beta \right) }{ C^{ \frac{N^2}{\left( N-1 \right)^2} } } \int_{ \mathbb{B} \setminus \mathbb{B}_{L \epsilon} } \frac{1}{|x|^{\beta}} G \left( |x| \right)^{ \frac{N^2}{N-1} } dx\\
    	&>0.
    \end{flalign*}
    Then the result is completed.
\end{proof}


\subsection*{Acknowledgment}
We would like to take this opportunity to thank the editor and the
reviewers again for their constructive comments and useful suggestions, and the time and eﬀorts
they have spent in the review process.

\section*{Declarations}

\noindent Consent to Participate declaration: not applicable

\noindent Consent to Publish declaration: not applicable

\noindent Ethics declaration: not applicable

\noindent Funding declaration: No funding was received for this work.

\end{document}